\documentclass{article}
\usepackage[english]{babel}
\usepackage{amsmath}
\usepackage{amsfonts}
\usepackage[colorlinks, linkcolor=blue, citecolor=blue, urlcolor=blue, bookmarks=false, hypertexnames=true]{hyperref}
\usepackage[nameinlink]{cleveref}
\usepackage{tikz}
\usepackage{tikz-cd}
\usepackage{enumitem}
\usepackage{bbm}
\usepackage{mathrsfs}

\usepackage{geometry}
\usepackage{amssymb, amsthm}
\DeclareMathOperator{\Cl}{Cl}
\DeclareMathOperator{\Gal}{Gal}
\DeclareMathOperator{\Fitt}{Fitt}
\DeclareMathOperator{\Frob}{Frob}
\DeclareMathOperator{\Div}{Div}
\DeclareMathOperator{\cond}{cond}
\DeclareMathOperator{\N}{N}

\newcommand{\Q}{\mathbb{Q}}
\newcommand{\Z}{\mathbb{Z}}
\newcommand{\F}{\mathbb{F}}
\newcommand{\Zp}{\mathbb{Z}_p}
\newcommand{\cO}{\mathcal{O}}
\newcommand{\cG}{\mathcal{G}}
\newcommand{\cL}{\mathcal{L}}
\newcommand{\cK}{\mathcal{K}}
\newcommand{\Lam}{\Lambda}
\newcommand{\Del}{\Delta}
\newcommand{\Th}{\Theta}
\newcommand{\nab}{\nabla}
\newcommand{\fl}{\mathfrak{l}}
\newcommand{\ff}{\mathfrak{f}}
\newcommand{\fm}{\mathfrak{m}}
\newcommand{\fq}{\mathfrak{q}}
\newcommand{\fp}{\mathfrak{p}}
\newcommand{\chio}{\chi_0}
\newcommand{\isoto}{\xrightarrow{\ \sim\ }}
\DeclareMathOperator{\rk}{rk}

\newtheorem{lemma}{Lemma}[subsection]
\newtheorem{theorem}[lemma]{Theorem}
\newtheorem{proposition}[lemma]{Proposition}

\theoremstyle{definition}
\newtheorem{definition}[lemma]{Definition}

\newtheorem{remark}[lemma]{Remark}

\theoremstyle{plain}
\newtheorem{mainthm}{Theorem}

\begin{document}

\title{\large{\textbf{HORIZONTAL IWASAWA THEORY AND APPLICATIONS}}}

\author{Abhiram Kumar}
\date{}

\maketitle
\begin{abstract}
Let $p$ be an odd prime, $F$ a totally real number field, and $H/F$ a finite CM abelian extension of order prime to $p$. Using the Ritter--Weiss modules at the finite layers, we construct a horizontal Iwasawa module $\nab_\infty$ and a horizontal $p$-adic $L$-function $\Theta_\infty$ along a tower of ray class fields of growing squarefree conductor. We prove a main conjecture for $\nab_\infty$, namely that $\Fitt_\Lambda(\nab_\infty) = (\Theta_\infty)$ over the non-Noetherian horizontal Iwasawa algebra $\Lambda$. Along the way, we also prove that $\nab_\infty$ admits a quadratic presentation over $\Lam$. Combining this with a density theorem of Kriz--Nordentoft, we show that for a positive proportion of cyclic degree-$p$ extensions $K/F$ in the tower, the $\chi_0$-component of the class group of $H\cdot K$ has the smallest size achieved by any such $K/F$. In particular, this size does not depend on the number of ramified primes in $K$.  

\end{abstract}
\setcounter{tocdepth}{1}
\tableofcontents
\thispagestyle{empty}
\section{Introduction}
\subsection{Motivation}\label{subsec:motivation}

Let $F$ be a totally real field, and $H/F$ a finite CM abelian
extension with $G=\Gal(H/F)$. The Brumer--Stark conjecture, proved away from $p=2$ by Dasgupta and
Kakde \cite{MR4513146} and over $\Z$ in \cite{DKSW23}, is deduced from a statement
about the Ritter--Weiss module $\nab_S^T(H)$, which packages
the $(S,T)$-class group of $H$ together with a divisor group supported on $S$, where $S$ and $T$ are finite sets of places of $F$. The statement they prove is that this module admits a
quadratic presentation, and its Fitting ideal is generated by a Stickelberger element $\Th_S^T(H)$ (see \S\ref{section:Stickelberger elements} for a definition):
\begin{equation}\label{eq:DK-intro}
\Fitt_{\Zp[G]^-}\bigl(\nab_S^T(H)^-_p\bigr)=\bigl(\Th_S^T(H)\bigr).
\end{equation}
An arithmetic invariant of $H$ is thus computed by an element $\Th_S^T(H)$ interpolating $L$-values. One can ask whether such an identity can itself be interpolated in an Iwasawa-theoretic tower. Along the cyclotomic $\mathbb{Z}_p$-extension of $H/F$, this has been carried out by Gambheera and Popescu \cite{GP25}, where they prove an equivariant main conjecture over the classical Iwasawa algebra $\Z_p[\![\Z_p]\!] \simeq \Z_p[\![T]\!]$. 

This paper carries out the interpolation in a different, \emph{horizontal}, direction: instead of a tower consisting of a single $\Z_p$-direction, one can add more and more tame primes to the conductor. The resulting tower is indexed by the number of primes that are allowed to ramify. The
relevant Iwasawa algebra is the completed group ring
$\Lambda=\Z_p[\![\prod\Del_i]\!]$ of an infinite product of non-trivial finite abelian $p$-groups $\Delta_i$. Unlike classical Iwasawa algebra, this ring is
neither Noetherian nor a domain, and its modules have no special structure theory. The first main theorem of this paper, Theorem \ref{thm:HIMC}, carries out the horizontal interpolation of Ritter Weiss modules and also horizontally interpolates equality (\ref{eq:DK-intro}), establishing a horizontal Iwasawa main conjecture.

To apply the horizontal interpolation of (\ref{eq:DK-intro}), we use Kriz and Nordentoft's theory of horizontal $p$-adic $L$-functions \cite{kriz2024horizontalpadiclfunctions}. One of their main results is that for an elliptic curve $E$, there is a positive proportion of characters $\chi$ for which the twisted $L$-value $L(E,\chi,1)$ does not vanish. This relies on their key density theorem, which states that given any non-zero element $\nu\in\Lam$, there is a finite set of characters $\{\chi_1,\dots,\chi_n\}$ such that every character $\chi$ has a translate $\chi\chi_i$ at which $\nu$ attains its minimal $p$-adic valuation (see Theorem \ref{thm: KN-pp}). This raises the question of whether all objects in the equality (\ref{eq:DK-intro}) can be interpolated horizontally, so that the theory of Kriz and Nordentoft can be applied to $(S,T)$-class groups.  

This paper applies (\ref{eq:DK-intro}) and the theory of horizontal $p$-adic $L$-functions to understand the $p$-part of the class group of degree-$p$ extensions, which is a well-studied problem in arithmetic statistics. The $p$-torsion conjecture says that for any $\epsilon >0$, one has $\#\Cl(E)[p] = O_{\epsilon, n, p, F}(D^{\epsilon})$ for every extension $E/F$ of degree $n$ and absolute discriminant $D$. In \cite{KW20}, Kl\"uners and Wang proved this conjecture when $E/F$ varies over $p$-extensions. To be more precise, let $t$ be the number of ramified primes in the degree-$p$ extension $E/F$, and let $t'= \max\{1,t\}$. They prove the rank bound
\begin{equation}\label{eqn:KW-bound}
\rk_p\bigl(\Cl(E)\bigr)\ \leq\ p\bigl(t'-1+\rk_p(\Cl(F))\bigr)
\end{equation}
which grows linearly in the number of ramified primes. Beyond upper bounds, the distribution of $p^\infty$-class groups and Selmer groups in degree $p$-twist families has been determined in the work of Smith \cite{Smith23}, which verifies the predictions of Cohen--Lenstra--Gerth for this family. 

\subsection{Main results}\label{subsec:main-results}

We fix some more notation and state our main results. Throughout, $p$ is a fixed odd prime. We assume that $G=\text{Gal}(H/F)$ has order prime to $p$. Let $c\in G$ be the complex conjugation and let $\chio\in\mathrm{Hom}(G,\overline{\F}_p^\times)$ be an odd character. There is a unique lift of $\chi_0$ which takes values in $\bar{\Q}_p^{\times}$, which we also denote by $\chi_0$. We set $\cO:=\Zp[\chio]$, a finite unramified extension of $\Z_p$ of residue degree $f:=[\cO/\fm_\cO:\F_p]$, where $\fm_{\cO}$ is the maximal ideal of $\cO$. For a finite extension $H'/H$ and a $\Z[\Gal(H'/F)]$-module $M$, we write $M_{\chio}$ for the $\chio$-component (see \S\ref{subsec:char-comp} for the definition). Since $\chio$ is odd, $M_{\chio}$ automatically lies in the $(-1)$-eigenspace $M^-$ of the action of $c$ on $M$. Thus we need not carry the minus superscript of (\ref{eq:DK-intro}) once we specialize to the $\chi_0$-component. Finally, let $S$ and $T$ be auxiliary finite disjoint sets of places of $F$ satisfying the
standard conditions \textup{(A1)--(A4)} of \S\ref{subsection-RW-modules}. The primes we allow in the conductor of $K/F$ in the horizontal Iwasawa tower are the following.

\begin{definition}\label{def:orderly-intro}
A prime $\fl$ of $F$ is \emph{orderly} for the data $(p,H,\chio,S,T)$ if
\begin{enumerate}[label=\textup{(O\arabic*)}]
\item $\fl\nmid p$, $\fl\nmid\cond(H/F)$, and $\fl\notin S\cup T$,
\item $\N\fl\equiv1\pmod p$,
\item $\chio(\Frob_\fl)\neq1$.
\end{enumerate}
\end{definition}

The terminology \emph{orderly} was introduced in \cite{kriz2024horizontalpadiclfunctions}. Conditions (O2) and (O3) are both conditions on the Frobenius class of $\fl$ in the single finite abelian extension $F(\mu_p)\cdot H_{\chio}$, where $H_{\chio}$ is the fixed field of $\ker\chio$. The definition of orderly primes is reminiscent of Taylor--Wiles primes that appear in the Taylor--Wiles method \cite{TaylorWiles}. By the Chebotarev density theorem, the set of all orderly primes has a density $\delta$ computed in \S\ref{subsec:density-delta}, and $\delta>0$ if and only if $H_{\chi_0} \not\subseteq F(\mu_p)$. If $H_{\chi_0} \subseteq F(\mu_p)$ then every prime $\fl \equiv 1 \pmod{p}$ splits completely in $H_{\chi_0}$, which means there are no orderly primes.

Let $\cL=\{\fl_1,\fl_2,\dots\}$ be the set of all orderly primes, ordered by the absolute norm. This ordering need not be unique, but we fix one throughout the paper. For Theorem \ref{thm:HIMC} below, $\cL$ can be taken to be any infinite set of orderly primes, but for Theorems \ref{thm:2A} and \ref{thm:2B}, we require $\cL$ to be the set of all orderly primes. For $n\geq1$, let
$F_n$ be the maximal $p$-power-degree sub-extension of the ray class field of $F$ of conductor
$\fl_1\cdots\fl_n$, and put
\[
H_n:=H\cdot F_n,\qquad \Del_n:=\Gal(H_n/H),\qquad H_\infty:=\bigcup_n H_n,\qquad
\Del_\infty:=\varprojlim_n\Del_n .
\]
In \S\ref{section: Construction of H RW module and Theta}, we construct from this data the horizontal Iwasawa algebra $\Lam\cong\cO[\![\Del_\infty]\!]$ and the
horizontal Ritter--Weiss module $\nab_\infty$, assembled from the $\chi_0$-components of the Ritter--Weiss modules $\nab_S^{T_n}(H_n)$, as defined in \cite{MR4513146}, along the horizontal tower. We also construct the horizontal $p$-adic $L$-function
$\Th_\infty\in\Lam$ as a projective limit of $\chio$-components of Stickelberger elements
after an Euler-factor renormalization. Our main result identifies the Fitting ideal of $\nab_\infty$ with the ideal generated by $\Theta_\infty$. This is an equivariant main conjecture in the horizontal direction. 

\renewcommand{\themainthm}{1}
\begin{mainthm}\label{thm:HIMC}
The $\Lam$-module $\nab_\infty$ admits a quadratic presentation $\Lam^d\to\Lam^d\to\nab_\infty\to0$ for some $d\geq0$, and we have an equality
\[
\Fitt_\Lam\bigl(\nab_\infty\bigr)=\bigl(\Th_\infty\bigr)
\]
of ideals of $\Lam$. In particular, $\Fitt_\Lam(\nab_\infty)$ is principal and closed.
\end{mainthm}
Our arithmetic statistical application concerns the family of degree-$p$ cyclic extensions
\[
\cK_p(\cL):=\bigl\{K/F\ :\ K/F\text{ cyclic of degree }p,\
\ff(K)\text{ a non-trivial squarefree product of primes of }\cL\bigr\},
\]
where $\ff(K)$ denotes the conductor of $K$, and order it by the  absolute norm $\N\ff(K)$. This ordering need not be unique, but we fix one. For a real number $X$, we write
$\cK_p(X,\cL)=\{K\in\cK_p(\cL):\N\ff(K)\leq X\}$, which a finite set. For $K\in\cK_p(\cL)$, we put
$H_K:=H\cdot K$, which is a CM field of degree $p\,[H:F]$ over $F$. The arithmetic statistical results below require two further conditions on $S$ and $T$, namely the depletion condition (C1) and the smoothing condition (C2) of \S\ref{section: size formula and AS applications}. 

Just to illustrate our result in the simplest case, we let $F=\Q$ and $H$ be an imaginary quadratic field with $H\not\subseteq\Q(\mu_p)$, and
let $\chio$ be its quadratic character so that $\cO=\Zp$ and $f=1$. Then $\cL$ consists of
the rational primes $\ell \not\in S \cup T$ with $\ell\equiv1\pmod p$ that are inert in $H$. This set has natural density
$\delta=\tfrac1{2(p-1)}$. For $K\in\cK_p(\cL)$, the group $\Cl(H_K)_{\chio}$ is the minus part of
the $p$-part of $\Cl(H_K)$. Thus $\#\Cl(H_K)_{\chio}$ is the $p$-part of the relative class
number $\#\Cl(H_K)/\#\Cl(K)$.

\renewcommand{\themainthm}{2a}
\begin{mainthm}\label{thm:2A}
Let $p,H,\chio,\cL$ be as above, and let $S$ and $T$ satisfy (A1)--(A4), (C1) and (C2). Let
$m:=\min\{v_p(\eta(\Th_\infty)):\eta\in\mathrm{Hom}(\Del_\infty,\mu_p)\}$, and set
\[
e:=v_p\bigl(\#\Cl(H)_{\chio}\bigr)+(p-1)\,m .
\]
Then $e$ is a non-negative integer, and a positive proportion of the fields of $\cK_p(\cL)$,
ordered by the absolute norm of the conductor, satisfy $v_p(\#\Cl(H_K)_{\chio})= e$; that is,
\[
\liminf_{X\to\infty}\
\frac{\#\bigl\{K\in\cK_p(X,\cL)\ :\ v_p\bigl(\#\Cl(H_K)_{\chio}\bigr)= e\bigr\}}
{\#\cK_p(X,\cL)}\;>\;0 .
\]
\end{mainthm}
A similar result holds when $F$ is an arbitrary totally real field with the notation as in the first paragraph of \S\ref{subsec:main-results}. 

\renewcommand{\themainthm}{2b}
\begin{mainthm}\label{thm:2B}
Let $F$ be a totally real field, let $S$ and $T$ satisfy (A1)--(A4), (C1) and (C2). Let $m$ be the minimum of $v_p(\eta(\Th_\infty))$ over all order $p$ characters $\eta$ of $\Delta_\infty$. Then the conclusion of
Theorem~\ref{thm:2A} holds with
 $e:=v_p(\#\Cl(H)_{\chio})+f(p-1)m$. 
\end{mainthm}

\medskip

\subsection{Methods}
\textbf{Methods towards Theorem 1.} The proof starts with the equality (\ref{eq:DK-intro}) at each layer $H_n$, applied to the $\chi_0$-component, which makes it an equality of ideals in the ring $\Lam_n = \cO[\Delta_n]$. Two compatibilities (Propositions \ref{prop:theta-norm-compat-upto-unit} and \ref{prop:RWcompat}) along the tower make these identities fit together, and both rely on the orderly primes conditions (O2) and (O3). The issue then is that the Fitting ideal and projective limit need not commute in general since $\Lambda$ is non-Noetherian. An algebraic argument, which lifts generators along the tower and uses the Mittag-Leffler property of the modules of relations, shows that $\nab_\infty$ is finitely generated over $\Lam$ and that $\nab_\infty \otimes_{\Lam} \Lam_n$ recovers the $\chi_0$-component of the Ritter--Weiss module of the $n$-th layer (Proposition \ref{prop:HIRW-module-fg}). Moreover, we also lift the quadratic presentation at each layer to obtain a quadratic presentation of $\nab_\infty$ over $\Lam$ from which Theorem \ref{thm:HIMC} follows.

Fitting ideals of projective limits in the non-Noetherian setting are studied in great generality by Popescu and Yin \cite{popescu2026fittingidealsprojectivelimits}. Our passage to the limit in \S\ref{section: Construction of H RW module and Theta} is self contained and relies on the Mittag-Leffler condition and on compactness arguments for the finite layers $\Lam_n$. The new input for Theorem \ref{thm:HIMC} lies in the finite-level compatibilities of Propositions \ref{prop:RWcompat}
and \ref{prop:theta-norm-compat-upto-unit}, which are made possible because of the conditions on orderly primes. This is also where our setting differs from the cyclotomic setting of \cite{GP25}, where their tower is a single $\Z_p$-extension and the relevant Iwasawa algebra is Noetherian. 

\medskip

\noindent\textbf{Methods towards Theorems 2a and 2b.} A distinct feature of our approach is that it applies the $p$-adic methods of Iwasawa theory to study a classical question in arithmetic statistics about the $p$-part of class groups. Under (C1) and (C2), the theorem of Dasgupta--Kakde for $H_K$, along with a size formula for quadratically presented modules over character group rings (Lemma \ref{lemma:DKSW size lemma}), gives a formula for $v_p(\#\Cl(H_K)_{\chi_0})$ in terms of the valuations $v_p(\eta^j(\Th_\infty))$ for $j=0,1,\dots, p-1$, where $\eta$ is a character of $\Delta_\infty$ cutting out $K$ (Proposition \ref{prop:size}). The density theorem of Kriz and Nordentoft (Theorem \ref{thm: KN-pp}) applied to $\Th_\infty$ provides finitely many characters $\eta_1,\eta_2,\dots,\eta_t$ such that every order-$p$ character $\eta$ has a translate $\eta\eta_i$ at which the minimal valuation $m$ is attained. A pigeonhole argument reduces the proportion to a ratio of counting functions, and a Selberg--Delange count shows that this ratio tends to $1/\N\fm_k$, where $\fm_k$ is a fixed ideal depending on the finitely many character $\eta_i$. 

We expect that our methods can also treat degree $p^n$-cyclic extension, and even non-cyclic abelian extensions of degree $p^n$. We hope to address these cases in future work. 

\medskip

\noindent \textbf{Outline of the paper:} Section~2 collects the algebraic and analytic preliminaries: Fitting ideals and their behavior under base change, quadratic presentations, and the density theorem of Kriz and Nordentoft. In Section~3 we recall the Ritter--Weiss module and the theorem of Dasgupta--Kakde that computes its Fitting ideal. Section~4 constructs the horizontal tower together with the algebra $\Lam$, the module
$\nab_\infty$, and the $L$-function $\Th_\infty$, and establishes the norm relations for the Stickelberger elements and the compatibilities among the Ritter--Weiss modules that
make these limits well defined, as well as the interpolation property of $\Th_\infty$. This section also computes the Chebotarev density $\delta$ of the set of orderly primes. We also show that $\nab_\infty$ is quadratically presented over $\Lam$, and the section concludes with a proof of Theorem \ref{thm:HIMC}. Section~5 deduces the arithmetic-statistical applications (Theorems~\ref{thm:2A} and~\ref{thm:2B}) through an explicit size formula and a Selberg--Delange count.

\medskip

\noindent \textbf{Acknowledgements.} This work was supported by the National Science Foundation through grant 2401384. This work is part of my PhD thesis. I am grateful to my advisor Carl Wang-Erickson for his guidance, feedback on numerous drafts and encouragement throughout this project. I would like to thank Cristian Popescu for valuable conversations. I would also like to thank Mohamed Moakher for his comments on an earlier draft of this paper. 

\medskip

\noindent \textbf{Statement of AI use:} GPT-6 Astra was used to identify references, specifically around the Selberg--Delange method, and also to learn background material. This was the only use of AI.

\section{Preliminaries}
In this section we collect the algebraic and analytic background that will be used in later sections. The algebraic concepts include Fitting ideals, quadratic presentation of modules, behavior of projective limits and tminimal quadratic presentation over local rings. We also discuss Kriz--Nordentoft's theory of horizontal Iwasawa algebras and state their density theorem on character zeros. 

\subsection{Fitting ideals}
Let $R$ be a commutative ring and let $M$ be a finitely generated $R$-module. Choose a presentation
\[
R^{(J)} \xrightarrow{\,A\,} R^n \longrightarrow M \longrightarrow 0,
\]
where $n$ is a positive integer and $J$ is an arbitrary index set. 
\begin{definition}
For an integer $i \ge 0$, the $i$-th Fitting ideal of $M$, denoted $\Fitt_R^i(M)$, is the ideal of $R$ generated by the determinants of all the (possibly infinitely many) $(n-i)\times(n-i)$ minors of the matrix $A$.  
The $0$-th Fitting ideal of $M$ is defined as 
\[
\Fitt_R(M) := \Fitt_R^0(M).
\]
\end{definition}
\noindent We recall some basic properties of the Fitting ideal in the following proposition. 
\begin{proposition}\label{prop:fitting-basic}
Let $R$ be a commutative ring and let $M$ be a finitely generated $R$-module.
\begin{enumerate}
\item The ideals $\text{Fitt}_R^i(M)$ are independent of the choice of presentation of $M$.
\item For any map of rings $R \to S$, 
\[
\text{Fitt}_{S}^i(M\otimes_RS) = \text{Fitt}_{R}^i(M)\cdot S
\]
\end{enumerate}
\end{proposition}
\noindent See \cite[\S 20.2]{eisenbud2013commutative} for a proof. 
\subsection{Quadratic presentation}
\begin{definition}
A finitely presented $R$-module $M$ is said to admit a quadratic presentation if there exists an exact sequence of $R$-modules
\[
R^d \xrightarrow{\,A\,} R^d \longrightarrow M \longrightarrow 0
\]
for some integer $d \ge 0$.
\end{definition}
In other words, $M$ admits a presentation in which the number of generators equals the number of relations. Quadratic presentations impose rigid constraints on the structure of Fitting ideals.
\begin{proposition}\label{prop:quadratic-fitt}
Let $R$ be a commutative ring and let $M$ be a finitely presented $R$-module admitting a quadratic presentation
\[
R^d \xrightarrow{\,A\,} R^d \longrightarrow M \longrightarrow 0.
\]
Then the $0$-th Fitting ideal of $M$ is principal and satisfies
\[
\mathrm{Fitt}_R(M) = (\det A).
\]
\end{proposition}
This observation is very useful in Iwasawa theory, where the relevant modules are often expected to admit quadratic presentations and their Fitting ideals are conjecturally principally generated by $p$-adic $L$-functions.

\smallskip

Over a local ring, a quadratic presentation can always be shrunk to the smallest possible size. This fact will be used crucially in \S\ref{section: Construction of H RW module and Theta}.

\begin{lemma}\label{lem:min-quad}
Let $(R,\fm)$ be a local ring with residue field $k$, and let $X$ be an $R$-module admitting a quadratic presentation. Let $d:=\dim_k(X/\fm X)$ be the minimal number of generators of $X$. Then $X$ admits a quadratic presentation $R^d\to R^d\to X\to0$. More precisely, for every surjection $\varphi\colon R^d\to X$ there is a matrix $A\in M_d(R)$ such that
\[
R^d\xrightarrow{\ A\ }R^d\xrightarrow{\ \varphi\ }X\longrightarrow0
\]
is exact. In other words, $\ker(\varphi)$ is generated by $d$ elements.
\end{lemma}
\begin{proof}
Let $R^D\xrightarrow{A_0}R^D\to X\to0$ be a quadratic presentation with $D>d$, and let $\bar A_0\in M_D(k)$ be the reduction of $A_0$ modulo $\fm$, where $k$ is the residue field. Since $D>d$, we have $\bar{A}_0\neq0$, and therefore some entry of ${A}_0$ does not lie in $\fm$, and hence is a unit. Using this unit we can perform elementary row and column operations to $A_0$ to assume that it has the form 
\[
A_0 = \begin{pmatrix}
1 & 0 \\
0 & A_1
\end{pmatrix}.
\]
Since $X \cong \mathrm{coker}(A_1)$, this gives the quadratic presentation $R^{D-1}\xrightarrow{A_1}R^{D-1}\to X\to0$. Repeating this we obtain a matrix $A'\in M_d(R)$ such that $R^d\xrightarrow{\ A'\ }R^d\xrightarrow{\ \varphi'\ }X\longrightarrow0
$ is exact.

Now let $\varphi\colon R^d\to X$ be any surjection. Since $R^d$ is free, there exists a $g\in M_d(R)$ such that $\varphi\circ g=\varphi'$. Both $\varphi$ and $\varphi'$ induce isomorphisms $k^d\isoto X/\fm X$, and thus $g$ also induces such an isomorphism. Therefore $g$ is invertible. and $A:=gA'$ has the required property.
\end{proof}

\subsection{Exactness of Projective Limits}
\begin{definition}
    Let $R$ be a commutative ring with identity, and let $\{M_i, \phi_{ji}\}$ be an inverse system of $R$-modules with transition maps $\phi_{ji}: M_j \rightarrow M_i$ for non-negative integers $j \geq i$. This inverse system is said to satisfy the Mittag-Leffler condition if for any $i$, the family $\{\phi_{ji}(M_j)\}_{j\geq i}$ of submodules of $M_i$ are eventually stationary. 
\end{definition} 
The Mittag-Leffler condition is automatically satisfied if either all morphisms $\phi_{ji}$ are surjective or all modules $M_i$ are of finite length.
We have the following proposition about projective systems which satisfy the Mittag-Leffler condition:
\begin{proposition}\label{prop:ML}
    Let $\{A_i\}_i, \{B_i\}_i, \text{ and }\{C_i\}_i$ be projective systems of $R$-modules, and let 
\begin{equation}
0 \longrightarrow A_i \xrightarrow{f_i} B_i \xrightarrow{g_i} C_i \longrightarrow 0
\end{equation}
be an exact sequence of the projective systems. Suppose $\{A_i\}_i$ satisfies the Mittag-Leffler condition. Then the sequence,
\begin{equation}\label{eq:proj-limit-exact}
0 \longrightarrow \varprojlim A_i \xrightarrow{f}  \varprojlim B_i \xrightarrow{g}  \varprojlim C_i \longrightarrow 0
\end{equation}
is exact. Here, the maps $f$ and $g$ are obtained as the projective limits of $\{f_i\}$ and $\{g_i\}$. 
\end{proposition}

\subsection{Horizontal Iwasawa algebras}

We follow  \cite{kriz2024horizontalpadiclfunctions} and recall the notion of horizontal Iwasawa algebras. We shall assume that $R$ is a commutative profinite ring. Let $p$ be an odd prime and $(G_n)_{n \geq 1}$ be a sequence of finite abelian groups. We can form the following product group 
\begin{equation*}
\begin{aligned}
    G_{\mathbb{N}} := \lim_{\substack{\longleftarrow \\ A\subset\mathbb{N} \\ \text{finite}}} \prod\limits_{i\in A} G_i
\end{aligned}    
\end{equation*}
where the transition maps are given by canonical projections
\begin{equation}
    \begin{aligned}
        \pi_{A,A'}: \prod_{i\in A}G_i \rightarrow \prod_{i\in A'}G_i
    \end{aligned}
\end{equation}
if $A' \subset A \subset \mathbb{N}$. For a finite set $A \subset \mathbb{N}$, the group $\prod_{i \in A} G_i$ is a product of discrete topological groups. This makes $G_{\mathbb{N}}$ a profinite group with the product topology. We define the \textit{horizontal Iwasawa algebra} as follows
\begin{equation}
    \begin{aligned}
        \Lambda^{\text{hor}} := R[\![G_{\mathbb{N}}]\!] = \lim_{\substack{\longleftarrow \\ A \subset \mathbb{N} \\ \text{finite}}}\lim_{\substack{\longleftarrow \\ I}}(R/I)\left[\prod_{i\in A} G_i\right]
    \end{aligned}
\end{equation}
where $I$ runs over open ideals of $R$. We say that $\Lambda^{\mathrm{hor}}$ is \emph{pro-$p$} if $G_{\mathbb{N}}$ is a pro-$p$ group, that is, if every $G_i$ is a $p$-group. In our applications, $R$ will be the ring of integers of a finite unramified extension of $\Q_p$. We refer to elements of $\Lambda^{\mathrm{hor}}$ as \textit{horizontal measures}. The algebra $\Lambda^{\mathrm{hor}}$ is an instance of the following general construction \cite[\S5.3]{RZ10}. For a commutative profinite ring $R$ and a profinite group $\mathscr{G}$, the \emph{complete group algebra} of $\mathscr{G}$ over $R$ is
\[
R[\![\mathscr{G}]\!]:=\varprojlim_{U}R[\mathscr{G}/U],
\]
where $U$ runs over the open normal subgroups of $\mathscr{G}$. For $U'\subseteq U$, the transition map $R[\mathscr{G}/U']\to R[\mathscr{G}/U]$ is induced by the projection $\mathscr{G}/U'\to\mathscr{G}/U$. Equivalently, $R[\![\mathscr{G}]\!]=\varprojlim_{I,U}(R/I)[\mathscr{G}/U]$, where $I$ runs over the open ideals of $R$. In particular, $R[\![\mathscr{G}]\!]$ is a profinite ring. The definition of $\Lambda^{\mathrm{hor}}$ above agrees with this construction for $\mathscr{G}=G_{\mathbb{N}}$.

The \emph{classical} Iwasawa algebra is the case $\mathscr{G}=\Gamma\cong\Z_p$. A choice of topological generator $\gamma$ of $\Gamma$ gives an isomorphism $\Z_p[\![\Gamma]\!]\cong\Z_p[\![T]\!]$ sending $\gamma$ to $1+T$, so the classical Ieasawa algebra is a regular local domain of dimension two. The horizontal Iwasawa algebra is not as well behaved. If some $G_n$ is non-trivial, then $R[G_n]$ contains zero-divisors and embeds in $\Lambda^{\mathrm{hor}}$, via the inclusion of $G_n$ as a factor of $G_{\mathbb{N}}$. Hence $\Lambda^{\mathrm{hor}}$ is an integral domain only when all the $G_n$ are trivial. If infinitely many $G_n$ are non-trivial, then $\Lambda^{\mathrm{hor}}$ is not Noetherian, unlike the classical Iwasawa algebra.

\begin{definition}\label{def:valuation of a measure}
    For a nonzero measure $\nu \in \Lam^{\mathrm{hor}}$, define its $p$-adic valuation by 
    \[
    v_p(\nu) := \inf_{\chi' \in \widehat{G}} v_p(\nu(\chi'))
    \]
\end{definition}

We will use the following key result on the $p$-adic valuation of horizontal measures on continuous characters in \S\ref{section: size formula and AS applications} to prove Theorem \ref{thm:2A}. 

\begin{theorem}[{\cite[Thm.~2.12]{kriz2024horizontalpadiclfunctions}}]\label{thm: KN-pp}
    Let $G$ be an abelian pro-$p$ group with finite exponent $e(G) < \infty$. Let $\nu \in \mathbb{Z}_p[\![G]\!]$ be a non-zero measure. There exists a finite set $M_{\nu} \subseteq\widehat{G}$ such that the following holds: for any continuous character $\chi \in \widehat{G}$ there exists $\xi \in M_{\nu}$ such that 
    \begin{equation}
        \begin{aligned}
            v_p(\nu(\chi\xi)) = v_p(\nu)
        \end{aligned}
    \end{equation}
\end{theorem}

Since $M_{\nu}$ is finite and independent of $\chi$, Theorem \ref{thm: KN-pp} yields that a \emph{positive proportion} of characters $\chi$ (in a sense made precise in \S \ref{section: size formula and AS applications}) satisfy $v_p(\nu(\chi)) = v_p(\nu)$. This fact will translate via the size formula of Proposition \ref{prop:size}, into a statement about the $p$-part of a positive proportion of class numbers in the family of degree-$p$ cyclic extensions. 

\begin{remark}\label{rem:KN-unramified}
    Theorem \ref{thm: KN-pp} is stated in \cite{kriz2024horizontalpadiclfunctions} for measures with coefficients in $\Z_p$, while we shall apply it to a measure with coefficients in the ring of integers $\cO$ of a finite unramified extension of $\Q_p$. The statement remains true in this generality for the following reason: let $\omega_1,\dots, \omega_f$ be a $\Z_p$-basis of $\cO$, and write a non-zero $\nu \in \cO[\![G]\!]$ as $\nu = \sum_k\omega_k\nu_k$ with $\nu_k \in \Z_p[\![G]\!]$. Thus $v_p(\nu) = \min_kv_p(\nu_k)$. Choose $k_0$ such that $v_p(\nu_{k_0}) = v_p(\nu)$, so that $\nu_{k_0} \neq 0$ and let $M_{\nu}$ be the finite set given by Theorem \ref{thm: KN-pp} for $\nu_{k_0}$. For $\chi \in \widehat{G}$, choose $\xi \in M_{\nu}$ with $v_p(\nu_{k_0}(\chi\xi)) = v_p(\nu_{k_0})$. Then $v_p(\nu) \leq v_p(\nu(\chi\xi)) \leq v_p(\nu_{k_0}(\chi\xi)) =v_p(\nu)$, and thus $v_p(\nu(\chi\xi)) = v_p(\nu)$.
\end{remark}

\section{Ritter--Weiss modules and the result of Dasgupta--Kakde} \label{section-DK}
In this section, we recall Ritter--Weiss modules, which were first constructed by Ritter and Weiss in their work on Stark units \cite{RW96}. They were further studied and used extensively by Dasgupta and Kakde in their work on the Brumer--Stark conjecture \cite{MR4513146}. We also state the main theorem of Dasgupta--Kakde about the Fitting ideal of these modules. This will be the starting point in our construction of the horizontal Iwasawa module. 

\subsection{Ritter--Weiss modules}\label{subsection-RW-modules}

Let $H/F$ be a finite abelian CM extension of number fields, with $F$ totally real, and let
\[
G := \Gal(H/F).
\]
Fix two non-empty finite disjoint sets of places $S$ and $T$ of $F$, and an odd prime $p$. We assume the following conditions on $S$ and $T$ following \cite{DKSW23}. They are conditions (A1), (A2), (A4), (A5) of \cite[\S~1.2]{DKSW23}, and condition (A3) is that $S \neq \emptyset$, which is part of our assumptions.
\begin{enumerate}[label=(A\arabic*)]\label{A1-A4}
    \item $S\cup T$ contains $S_{\text{ram}} \cup S_\infty$.
    \item The torsion subgroup of $$\mathcal{O}^{*}_{H,S_\infty, T} = \{u \in \cO_H^{\times} : u \equiv 1 \pmod{\mathfrak{q}} \text{ for all primes } \mathfrak{q} \text{ above primes in } T\}$$ is trivial
    \item $S \supset \{v \in S_{\text{ram}}: v \mid p\}$
    \item $T \supset \{v \in S_{\text{ram}}: v \nmid p\}$
\end{enumerate}

Let $S_H$ and $T_H$ denote the sets of primes of $H$ above $S$ and $T$, respectively. Let $\Cl^T(H)$ be the ray class group of $H$ with conductor equal to the product of primes in $T_H$. This group is defined as 
\[
\Cl^T(H) : = I_T(H)/P_T(H)
\]
where $I_T(H)$ is the group of fractional ideals of $H$ relatively primes to the primes in $T_H$, and $P_T(H)$ is its subgroup generated by principal ideals $(\alpha)$ where $\alpha \in \cO_H$ satisfies $\alpha \equiv 1 \pmod{\fp}$ for all $\fp \in T_H$. Define $\Cl_S^T(H)$ to be the quotient of $\Cl^T(H)$ by the subgroup generated by classes of primes in $S_H$. 
Let
\[
\Div_S(H) := \bigoplus_{w \in S_H} \mathbb{Z}\cdot w
\]
be the free abelian group generated by the places of $H$ above $S$, and let $\Div_S^0(H)$ be its subgroup of degree-zero divisors. Following \cite{DKSW23}, we also write $X_{S,H} : = \Div_S^0(H)$. All of these groups are naturally $\mathbb{Z}[G]$-modules via the Galois action. The \emph{Ritter--Weiss module} associated to $(H/F,S,T)$ is the $\mathbb{Z}[G]$-module $\nabla_S^T(H)$, which sits in the fundamental exact sequence:
\begin{equation}\label{eq:RW-def}
0 \longrightarrow \Cl_S^T(H) \longrightarrow \nabla_S^T(H) \longrightarrow \Div_S^0(H) \longrightarrow 0.
\end{equation}
For a detailed definition of $\nabla_S^T(H)$, refer to \cite[\S 4]{DKSW23}. The module $\nabla_S^T(H)$ is finitely generated over $\mathbb{Z}[G]$, and tensoring with $\mathbb{Z}_p$ yields a finitely generated $\mathbb{Z}_p[G]$-module
\[
\nabla_S^T(H)_p := \nabla_S^T(H) \otimes_{\mathbb{Z}} \mathbb{Z}_p.
\]
Denote the complex conjugation in $G$ by $c$. We define $\mathbb{Z}[G]^-$ by 
\[
\mathbb{Z}[G]^-:=\mathbb{Z}[G]/(1+c)
\] 
For a $\mathbb{Z}[G]$-module $M$, we write $M^-$ to mean $M \otimes_{\mathbb{Z}[G]}\mathbb{Z}[G]^- \simeq M/(1+c)M$.

\subsection{Stickelberger elements}\label{section:Stickelberger elements}
Recall for a character $\chi$ of $G$ and finite sets $S$ and $T$ of places of $F$ as before, we have $L$-functions
\[
  L_S(\chi,s)=\prod_{\fq\notin S}\bigl(1-\chi(\fq)\N\fq^{-s}\bigr)^{-1},\qquad
  L_S^{T}(\chi,s)=L_S(\chi,s)\prod_{\fq\in T}\bigl(1-\chi(\fq)\N\fq^{\,1-s}\bigr),
\]
The product here runs over finite primes, and we use the following standard convention: for a finite prime $\fq$ of $F$, we define $\chi(\fq) : = \chi(\Frob_{\fq})$ if $\chi$ is unramified at $\fq$, and $\chi(\fq):=0$ otherwise. In particular, the Euler factor at $\fq \not\in S$ and the smoothing factor at $\fq \in T$ are both equal to $1$ when $\chi$ is ramified at $\fq$.

We recall here a fact about the order of vanishing at $s=0$ of $L_S(\chi,s)$. Let $G_v \subset G$ be the decomposition group at a place $v\in S$. For a non-trivial $\chi \in \widehat{G}$, we have 
    \begin{equation}\label{eqn:order-of-vanishing-of-L_S(chi,s)}
        \text{ord}_{s=0}L_S(\chi,s) = \#\{v\in S: \chi(G_v) = 1\}.
    \end{equation}
If $\chi$ is the trivial character, then the order of vanishing is given by $\#S-1$.    
\begin{definition}\label{defn:Stickelberger element}
 The Stickelberger element $\Th_S^{T}(H)$ is the unique element in $\mathbb{C}[G]$ defined by
\[
\chi\bigl(\Th_S^{T}(H)\bigr)=L_S^{T}(\chi^{-1},0)
\]
for all
$\chi\in\widehat{G}$.   
\end{definition}
Assume that $T$ satisfies the Deligne--Ribet integrality condition that $T$ contains two primes of different residue characteristic, or one prime of residue characteristic greater than $[F:\Q]+1$.  A theorem of Deligne--Ribet \cite{DeligneRibet} guarantees that we have $\Th_S^{T}(H)\in\Z_p[G]$. This is used in \cite[\S1.2]{DKSW23} even when $T$ contains certain primes of $F$ that ramify in $H$ (see condition (A5) of \cite[\S1.2]{DKSW23}).

\subsubsection{Dasgupta--Kakde's result}

In \cite{MR4513146}, Dasgupta and Kakde prove an unconditional result about the Fitting ideal of these Ritter--Weiss modules from which they derive the Brumer--Stark conjecture away from $2$ and it is extended to include the prime $2$ in \cite{DKSW23}. The result is as follows.

\begin{theorem}[{\cite[Thm.~1.2]{DKSW23}}]
\label{thm: DKSW main}
Let $p$ be a prime. Assume $S$ and $T$ satisfy conditions (A1)-(A4) defined above. Then $\nabla_S^T(H/F)^-_p$ is quadratically presented as a $\mathbb{Z}_p[G]^-$-module and there is an equality of the following ideals of $\Z_p[G]^-$
\begin{equation*}
    \begin{aligned}
        \mathrm{Fitt}_{\mathbb{Z}_p[G]^-}(\nabla_S^T(H/F)_{p}^-) = (\Theta_S^T(H)/2^t)
    \end{aligned}
\end{equation*}
where $t = \#(S_\infty \cap T)$.
\end{theorem}

\begin{remark}
    If we take $p$ to be an odd prime, then $2$ is invertible in $\Z_p[G]$ and hence 
    \[
    \Fitt_{\Z_p[G]^-}(\nab_S^T(H/F)^-_p) = (\Theta_S^T(H))
    \]
    We work with an odd prime $p$ throughout this paper, and thus suppress the $2^t$ in the above theorem. 
\end{remark}
One can regard Theorem \ref{thm: DKSW main} as a finite level specialization of an Iwasawa main conjecture, in which the Fitting ideal of an arithmetic module is generated by an analytic element built from $L$-values. As we climb the horizontal tower in \S\ref{section: Construction of H RW module and Theta}, the identities at each layer should patch together into a single statement over the horizontal Iwasawa algebra, relating a limit module to a horizontal $p$-adic $L$-function. Making this precise is the content of \S\ref{section: Construction of H RW module and Theta}.  

We now discuss \textit{character group rings} following \cite{DKSW23}. Let $\cO$ denote the ring of integers of a finite extension of $\Q_p$ containing all the values of all characters $\chi \in \hat{G}$. In \S\ref{subsec:char-comp} we work with a specific choice of $\cO$. We have a $\Z_p$-algebra injection
\[
\Z_p[G] \longrightarrow \prod\limits_{\chi \in \hat{G}} \cO, \qquad  x \mapsto (\chi(x)).
\]
For every $\mathrm{Gal}(\bar\Q_p/\Q)$-stable set of characters $\Psi \subset \hat{G}$, define the character group ring $R_{\Psi}$ by 
\[
R_{\Psi} = \mathrm{Image}\big(\Z_p[G] \to \prod\limits_{\psi \in \Psi}\cO \big)
\]
One reason to define these rings is to view the Stickelberger element $\Th_S^T(H)$ as a nonzerodivisor. This property is crucial to apply the conclusion of the following size lemma. 

\begin{lemma}[{\cite[Lemma~2.6]{DKSW23}}]\label{lemma:DKSW size lemma}
    Let $M$ be a quadratically presented module over a character group ring $R_{\Psi}$, and let $\Fitt_{R_{\Psi}}(M) = (x)$. Then $M$ is finite if and only if $x$ is a nonzerodivisor, and in this case we have
    \[
    \#M = \#\big(\Z_p/\prod_{\psi \in \Psi}\psi(x)\big)
    \]
\end{lemma}
We apply the above lemma to the Ritter--Weiss module $\nab_S^T(H/F)^-_p$ and its character components in \S\ref{section: size formula and AS applications} in order to deduce Theorems \ref{thm:2A} and \ref{thm:2B}.

\section{Construction of the horizontal Iwasawa module and the horizontal $L$-function}\label{section: Construction of H RW module and Theta}
In this section, we derive the compatibility of a component of the Ritter--Weiss modules and the corresponding Stickelberger elements in a horizontal tower. We thereby construct the horizontal Iwasawa Ritter--Weiss module $\nabla_S^T(H_\infty)$ and the horizontal $p$-adic $L$-function $\Theta_S^T(H_\infty)$, by taking suitable projective limits. We conclude the section with a proof of Theorem \ref{thm:HIMC}.

Recall that we have fixed an odd prime $p$ and a finite CM abelian extension $H/F$ of a totally real field $F$ with Galois group $G = \text{Gal}(H/F)$, whose degree is prime to $p$. We also fix an odd character $\chi_0 \in \text{Hom}(G,\bar{\mathbb{F}}_p^{\times})$ and orderly primes $\{\fl_i\}_{i\geq 1}$ of $F$ which have a positive density $\delta$ (computed in \S\ref{subsec:density-delta}) among the set of all primes of $F$. Let $F_n$ be the maximal $p$-power degree sub-extension of the ray class field of $F$ of conductor $\fl_1\fl_2\cdots \fl_n$ and set 
\[
  H_n=H\cdot F_n,\quad
  G_n=\Gal(H_n/F),\quad
  \Delta_n=\Gal(H_n/H),\quad
  \mathcal{G}=\Gal(H_\infty/F).
\]   
Each $F_n$ is totally real and hence each $H_n$ is CM with the complex conjugation $c$ as $H$. We have also fixed finite disjoint non-empty sets of places $S$ and $T$ of $F$, and $T_n = T \sqcup \{\fl_1,  \fl_2, \dots, \fl_n\}$. These finite sets of places satisfy \textup{(A1)--(A4)} (\ref{A1-A4}), and each $\fl_i$ ($i\le n$) is unramified in $H$ but may ramify in $H_n$ and is therefore forced into $T_n$ by \textup{(A4)}.

For each $n\geq 1$, we have the Ritter--Weiss module $\nabla_S^{T_n}(H_n)_p^-$ and the Stickelberger element $\Theta_S^{T_n}(H_n)$ of \S\ref{section-DK}, and due to Theorem \ref{thm: DKSW main} we have the equality of the following ideals of $\mathbb{Z}_p[G_n]^-$
\begin{equation}\label{eq:DK-level-n}
    \text{Fitt}_{\mathbb{Z}_p[G_n]^-}(\nabla_S^{T_n}(H_n)_p^-) = (\Theta_S^{T_n}(H_n)).
\end{equation}

\subsection{Density of the orderly primes}\label{subsec:density-delta}

Recall the orderly primes of Definition \ref{def:orderly-intro}. Conditions (O2) and (O3) are Frobenius conditions in the finite abelian extension
\[
M:=F(\mu_p)\cdot H_{\chio},\qquad H_{\chio}=H^{\ker\chio},
\]
namely $\Frob_\fl$ trivial on $F(\mu_p)$ (i.e.\ $\N\fl\equiv1\bmod p$) and $\Frob_\fl$ non-trivial on $H_{\chio}$ (i.e.\ $\chio(\Frob_\fl)\neq1$). Excluding the finitely many primes failing (O1), the Chebotarev density theorem gives
\[
\delta\;=\;\frac{\#\{\sigma\in\Gal(M/F):\sigma|_{F(\mu_p)}=\mathrm{id},\ \sigma|_{H_{\chio}}\neq\mathrm{id}\}}{[M:F]} .
\]
For $F=\Q$, $H$ imaginary quadratic with $H\not\subseteq\Q(\mu_p)$, and $\chio=\chi_H$: here $H_{\chio}=H$, and we have that $\Q(\mu_p)$ and $H$ are linearly disjoint over $\Q$, so $\Gal(M/\Q)\cong(\Z/p)^\times\times\Gal(H/\Q)$. Hence the density is given by
\[
\delta=\frac{1}{p-1}\cdot\frac12=\frac{1}{2(p-1)} .
\]
Over an arbitrary totally real field $F$, the elements $\sigma\in\Gal(M/F)$ with $\sigma|_{F(\mu_p)}=\mathrm{id}$ form the subgroup $\Gal(M/F(\mu_p))$, which is isomorphic to $\Gal\bigl(H_{\chio}/(H_{\chio}\cap F(\mu_p))\bigr)$ and so it has order $[H_{\chio}:H_{\chio}\cap F(\mu_p)]$. Since $M=F(\mu_p)\cdot H_{\chio}$, only the identity element of this subgroup is trivial on $H_{\chio}$. Hence
\[
\delta=\frac{1}{[F(\mu_p):F]}\cdot\Bigl(1-\frac{1}{[H_{\chio}:H_{\chio}\cap F(\mu_p)]}\Bigr) .
\]
When $F(\mu_p)$ and $H_{\chi_0}$ are linearly disjoint over $F$, the index $[H_{\chio}:H_{\chio}\cap F(\mu_p)]$ equals $[H_{\chio}:F]$. In particular, $\delta>0$ if and only if $H_{\chio}\not\subseteq F(\mu_p)$. If $H_{\chio}\subseteq F(\mu_p)$, then every prime $\fl$ with $\N\fl\equiv 1\pmod p$ splits completely in $F(\mu_p)$, and hence in $H_{\chio}$. Thus $\chio(\Frob_\fl)=1$ and there are no orderly primes.

\subsection{The character component}\label{subsec:char-comp}

We discuss here what passing to the $\chi_0$-component of the module means. We have $\chi_0 \in \text{Hom}(G,\bar{\mathbb{F}}_p^{\times})$, which has a unique Teichm\"uller lift to $\widetilde{\chi_0} \in \text{Hom}(G, \bar{\mathbb{Q}}_p^{\times})$. 
Let 
\[
\cO := \mathbb{Z}_p[\chi_0] = \mathbb{Z}_p[\widetilde{\chi_0}(g): g \in G].
\]
The prime to $p$ part of $G_n$ is independent of $n$, and the character $\chi_0$ can be extended to a character of $G_n$ for all $n$ by making it trivial on the $p$-Sylow subgroup $\Delta_n$ of $G_n$. Define the idempotent $e_{\chi_0} \in \cO[G]$ by 
\[
e_{\chi_0} = \frac{1}{|G|} \sum\limits_{g\in G}\widetilde{\chi_0}(g)^{-1}\cdot g.
\]
The corresponding idempotent in $\cO[G_n]$ is also denoted $e_{\chi_0}$ and it is the image of $e_{\chi_0}$ under the map $\cO[G] \to \cO[G_n]$ sending $g \mapsto (g,1)$. Now for a $\mathbb{Z}[G_n]$-module $M$, we define its $\chi_0$-component by 
\begin{equation}\label{eq:chi-comp-defn}
M_{\chi_0} := e_{\chi_0}(M\otimes_{\mathbb{Z}}\cO).
\end{equation}
This is a module for the ring $\Lambda_n := \cO[\Delta_n]$, and by passing to the $\chi_0$-component of module in equation \eqref{eq:DK-level-n}, we get
\begin{equation}\label{eq:DK-level-n-chi}
\text{Fitt}_{\mathcal{O}[\Delta_n]}(\nabla_S^{T_n}(H_n)_{\chi_0}) = (\Theta_S^{T_n}(H_n)_{\chi_0}).
\end{equation}
Note that since $p$ is odd, $2$ is invertible in $\cO[G_n]$ and we can define $M^+$ and $M^-$ as the images of $e^{\pm} : = \frac{1\pm c}{2}$. By our hypothesis, $\chi_0$ is an odd character and thus $e_{\chi_0}e^- = e_{\chi_0}$. Therefore the $\chi_0$-component is already contained in the minus part of the module. 

\medskip

\noindent\textbf{The rings $\Lam_n$ and $\Lam$:} Let $\nab_n := \nab_S^{T_n}(H_n)_{\chio}$ and $\theta_n := \Th_S^{T_n}(H_n)_{\chio}:=e_{\chio}\Th_S^{T_n}(H_n)$. Write $G_n = G_n'\times \Delta_n$, where the prime to $p$ part $G_n'$ is isomorphic to $G$ for all $n\geq 1$. The map $\cO[\Delta_n] \to e_{\chio}\cO[G_n]$ is an isomorphism of $\cO$-algebras, by which we identify $\Lam_n = e_{\chio}\cO[G_n]$ with $\cO[\Delta_n]$. The ring $\Lam_n$ is local and we equip it with its $p$-adic topology. Restriction $G_{n+1} \to G_n$ induces surjections $\pi_{n+1,n}: \Lam_{n+1} \to \Lam_n$, and we define 
\[
\Lam : = \lim\limits_{\substack{\longleftarrow \\ n}}\Lam_n = e_{\chio}\cO[\![\cG]\!] \simeq \cO[\![\Delta_{\infty}]\!], 
\]
with projections $\pi_n:\Lam \to \Lam_n$. We equip $\Lam$ with the inverse limit topology, and thus $\Lam$ is a profinite ring, and the ideals $\ker(\pi_n) + p^j\Lam$ form a basis of open neighborhoods of $0$. It is also a local ring with maximal ideal $\fm_{\Lam} : = \lim \fm_n$.

For a continuous character $\eta: \Del_\infty \to \overline{\Q}_p^{\times}$, we write $\chio \eta$ for the character of $\cG$ which is $\chio$ on $\cG'$ and $\eta$ on $\Del_\infty$. We also use  $\eta: \Lam \to \overline{\Q}_p^{\times}$ for the continuous $\cO$-algebra homomorphism $e_{\chio} \mapsto (\chio \eta)(g)$. Under the isomorphism $\Lam \simeq \cO[\![\Delta_\infty]\!]$ this is the evaluation of measures at $\eta$. If $\eta$ factors through $\Del_n$ for some $n\geq 1$, then it induces a map $\eta: \Lam_n \to \overline{\Q}_p^{\times}$, and $\eta = \eta \circ \pi_n$ on $\Lam$. In particular, $\eta(\theta_n) = (\chio \eta)(\Th_S^{T_n}(H_n))$, since $(\chio \eta)(e_{\chio}) =1$.

\subsubsection{Norm relations and units}\label{section:norm-relations-and-units}

In this section, we show that the elements $\theta_n$ are compatible under the maps $\pi_{n+1,n}$ up to an explicit Euler factor. For a prime $\fq$ of $F$ unramified in $H$, we write $\chi_0(\fq):= \chio(\Frob_{\fq})$, with $\Frob_{\fq} \in G$ as in \S\ref{section:Stickelberger elements}. For each $i\geq 1$, we fix a Frobenius element $\sigma_i \in \cG$ at $\fl_i$. In other words, we choose a prime $\mathcal{L}_i$ of $H_\infty$ above $\fl_i$ and an element $\sigma_i$ of its decomposition group in $\cG$ that induces the map $x \mapsto x^{\N\fl_i}$ on the residue field of $\mathcal{L}_i$. For every finite subextension $L/F$ of $H_\infty/F$ in which $\fl_i$ is unramified, the restriction $\sigma_i|_{L}$ is the Frobenius at $\fl_i$ in $\mathrm{Gal}(L/F)$. In particular, $\sigma_i|_{H} = \Frob_{\fl_i}$, and $\chi(\sigma_i) = \chi(\fl_i)$ for every character $\chi$ of $\mathcal{G}$ of finite order which is unramified at $\fl_i$. We define for $i\geq 1$,
\[
u_i : = e_{\chi_0}(1-\sigma_i^{-1}\N\fl_i) \ \in \ \Lam.
\]
For $n\geq 1$ the prime $\fl_{n+1}$ is unramified in $H_n$, and $\pi_n(u_{n+1}) = e_{\chi_0}(1-\sigma_{\fl_{n+1}}^{-1}\N\fl_{n+1}) \in \Lam_n$, with $\sigma_{\fl_{n+1}} = \Frob_{\fl_{n+1}} \in G_n$ as above, does not depend on the choice of $\sigma_{n+1}$. On the other hand, for $i\leq n$ the element $\pi_n(u_i)$ may depend on the choice of $\sigma_i$.

\begin{lemma}\label{lem:u is a unit}
    For every $i\geq 1$, the element $u_i$ is a unit of $\Lam$ and $\pi_n(u_i) \in \Lam_n^{\times}$ for all $n\geq 1$.
\end{lemma}
\begin{proof}
    The reduction map $\Lam \to k:=\cO/\fm_{\cO}$ sends $e_{\chio}g$ to the reduction of $\chio(g|_H)$, since every element of $\Delta_\infty$ maps to $1$. Hence it sends $u_i$ to the reduction of $1-\chio(\fl_i)^{-1}\N\fl_i$, which is the same as the reduction of $1-\chio(\fl_i)^{-1}$ because $\N\fl_i \equiv 1 \pmod{p}$ by (O2). This is nonzero by (O3), since the reduction of $\chi_0(\fl_i)$ is $\chio(\Frob_{\fl_i}) \neq 1$ in $\overline{\mathbb{F}}_p^{\times}$. As $\Lam$ is a local ring with residue field $k$, we get $u_i \in \Lam^{\times}$.
\end{proof}

The following proposition shows that the Stickelberger elements $\theta_n$ are compatible up to the units $\pi_n(u_{n+1})$. This lets us define the horizontal $p$-adic $L$-function as the projective limit of $\theta_n$, after normalization.

\begin{proposition}\label{prop:theta-norm-compat-upto-unit}
For every $n\geq 1$, we have 
\[  
\pi_{n+1,n}(\theta_{n+1})=\pi_n(u_{n+1})\,\theta_n
\]
\end{proposition}
\begin{proof}
We first show that
\begin{equation}\label{eq:proj-of-theta}
  \pi_{n+1,n}\bigl(\Th_S^{T_{n+1}}(H_{n+1})\bigr)=\Th_S^{T_{n+1}}(H_n)
  =\bigl(1-\sigma_\fl^{-1}\N\fl\bigr)\,\Th_S^{T_n}(H_n).
\end{equation}
For the first equality let $\chi\in\widehat{G_n}$ and let $\widetilde\chi$ be its
inflation to $G_{n+1}$. Since $\widetilde\chi$ is trivial on
$\Gal(H_{n+1}/H_n)$ it is unramified at $\fl$, and Artin $L$-functions are
inflation-invariant, so $L_S^{T_{n+1}}(\widetilde\chi^{\,-1},s)=
L_S^{T_{n+1}}(\chi^{-1},s)$; evaluating at $s=0$,
\[
  \chi\bigl(\pi_{n+1,n}\Th_S^{T_{n+1}}(H_{n+1})\bigr)
  =\widetilde\chi\bigl(\Th_S^{T_{n+1}}(H_{n+1})\bigr)
  =L_S^{T_{n+1}}(\chi^{-1},0)
  =\chi\bigl(\Th_S^{T_{n+1}}(H_n)\bigr),
\]
and equality on all $\chi\in\widehat{G_n}$ gives the first equality of
\eqref{eq:proj-of-theta}. For the second equality, every $\chi\in\widehat{G_n}$ is unramified
at $\fl$, and
\[
  L_S^{T_{n+1}}(\chi^{-1},0)=\bigl(1-\chi^{-1}(\fl)\N\fl\bigr)L_S^{T_n}(\chi^{-1},0)
  =\chi\bigl((1-\sigma_\fl^{-1}\N\fl)\Th_S^{T_n}(H_n)\bigr).
\]
Applying $e_{\chio}$ to \eqref{eq:proj-of-theta} and using
$\pi_{n+1,n}\circ e_{\chio}=e_{\chio}\circ\pi_{n+1,n}$ gives
\[
\pi_{n+1,n}(\theta_{n+1})=e_{\chio}(1-\sigma_\fl^{-1}\N\fl)\,\theta_n
=\pi_n(u_{n+1})\theta_n.
\]
which proves the proposition
\end{proof}
We now normalize the Stickelberger elements by these units $u_i$ and define  
\[
\hat{\theta}_n : = \pi_n(u_1u_2\cdots u_n)^{-1}\theta_n \quad \in \; \Lambda_n
\]
so that $\pi_{n+1,n}(\hat{\theta}_{n+1}) = \hat{\theta}_n$ for all $n\geq 1$. Also, since $\pi_n(u_1u_2\cdots u_n)$ is a unit of $\Lam_n$ by Lemma \ref{lem:u is a unit}, we get that the ideals generated by $\hat{\theta}_n$ and $\theta_n$ are the same. Thus we have,
\begin{equation}\label{eqn:DK-level-n-chio}
\Fitt_{\Lambda_n}(\nab_n) = (\theta_n) = (\hat{\theta}_n).
\end{equation}

\begin{definition}
    The horizontal $p$-adic $L$-function is defined as 
    \[
   \Th_\infty:=\varprojlim_n\widehat\theta_n\ \in\ \Lam=\varprojlim_n \Lambda_n .
    \]
\end{definition}

The projective limit in the above definition makes sense because the elemenets $\{\hat{\theta}_n\}_{n\geq 1}$ form a compatible system under the transition maps $\pi_{n+1,n}$. 

\begin{remark}\label{remark:Th depends on Frob}
    The element $\Th_\infty$ depends on the choice of the Frobenius elements $\sigma_i$, but only up to a unit of $\Lam$. This is because if $\sigma_i'$ is another choice with corresponding elements $u_i', \hat{\theta}_n'$ and $\Th_\infty'$, then $w_i := u_i'u_i^{-1} \in \Lam^\times$. For $i\geq 2$, the elements $\sigma_i$ and $\sigma_i'$ have the same restriction to $H_{i-1}$ and thus $\pi_{i-1}(w_i)=1$. Therefore the units $\pi_n(w_1w_2\cdots w_n) \in \Lam_n^\times$ are compatible under the maps $\pi_{n+1,n}$ and define a unit $w \in \Lam^\times$, and we get $\Th_\infty' = w^{-1}\Th_\infty$. In particular, the ideal generated by $(\Th_\infty)$ does not depend on these choices. 
\end{remark}

In the below proposition, we prove the interpolation property of $\Th_{\infty}$.

\begin{proposition}\label{prop:interpolation of Th}
    Let $\eta: \Delta_\infty \to \overline{\Q}_p^{\times}$ be a continuous character, $\ff(\eta)$ be its conductor, and $\cO[\eta]$ be the ring generated over $\cO$ by the values of $\eta$. Then we have
    \[
    \eta(\Th_\infty) \ = \ L_S^T((\chio\eta)^{-1},0) \cdot \prod\limits_{\fl_i \mid \ff(\eta)} (1-(\chio\eta)(\sigma_i)^{-1}\N\fl_i)^{-1},
    \]
    and each factor in the product is a unit in $\cO[\eta]$. In particular,
    \[
    v_p(\eta(\Th_\infty)) = v_p(L_S^T((\chio\eta)^{-1}, 0 )) \qquad \mathrm{and} \qquad \mathbf{1}(\Th_{\infty}) = L_S^T(\chio^{-1},0) = \chio(\Th_S^T(H))
    \]
    for the trivial character $\mathbf{1}$ of $\Del_\infty$.
\end{proposition}
\begin{proof}
Fix an integer $n$ such that $\eta$ factors through $\Del_n$, so that $\ff(\eta)\mid\fl_1\cdots\fl_n$. Since $\chio$ is unramified at every $\fl_i$ by (O1), the character $\chio\eta$ of $G_n$ is ramified at $\fl_i$ if and only if $\fl_i\mid\ff(\eta)$. By definition of $\Th_\infty$ and $\hat\theta_n$, we have
\[
\eta(\Th_\infty)=\eta(\hat\theta_n)=\eta(\theta_n)\prod_{i=1}^n\eta(u_i)^{-1},\qquad\eta(u_i)=1-(\chio\eta)(\sigma_i)^{-1}\N\fl_i,
\]
and $\eta(\theta_n)=(\chio\eta)(\Th_S^{T_n}(H_n))=L_S^{T_n}((\chio\eta)^{-1},0)$. By the definition of $L_S^{T_n}$ and the convention of \S\ref{section:Stickelberger elements}, we have
\[
L_S^{T_n}\bigl((\chio\eta)^{-1},0\bigr)=L_S^{T}\bigl((\chio\eta)^{-1},0\bigr)\prod_{i=1}^n\bigl(1-(\chio\eta)^{-1}(\fl_i)\N\fl_i\bigr),
\]
where the $i$-th factor equals $1$ if $\fl_i\mid\ff(\eta)$, and equals $1-(\chio\eta)(\sigma_i)^{-1}\N\fl_i$ if $\fl_i\nmid\ff(\eta)$. Substituting this, we get that the factors with $\fl_i\nmid\ff(\eta)$ cancel, and this gives the formula. Also since $\N\fl_i\equiv1\pmod p$, we get $1-(\chio\eta)(\sigma_i)^{-1}\N\fl_i\equiv1-\chio(\fl_i)^{-1}$, which is a unit by (O3). Finally, for $\eta=\mathbf{1}$ the product is empty, and $L_S^T(\chio^{-1},0)=\chio(\Th_S^T(H))$ by Definition \ref{defn:Stickelberger element}. 
\end{proof}

\begin{remark}\label{rem:nonvanishing}
If we assume condition (C1) of \S\ref{section: size formula and AS applications}, then $L_S^T((\chio\eta)^{-1},0)\neq0$ for every $\eta$, and hence $\eta(\Th_\infty)\neq0$ by Proposition \ref{prop:interpolation of Th}. In particular we get $\Th_\infty\neq0$. This is used to apply Theorem \ref{thm: KN-pp} in \S\ref{section: size formula and AS applications}.
\end{remark}

\subsection{Compatibility of the Ritter--Weiss modules}
We now turn to the compatibility of the Ritter--Weiss modules in our horizontal tower. Fix $n\geq1$ and put $\fl = \fl_{n+1}$ to simplify notation in this section. Define the $\mathbb{Z}[G_n]$-module
\[
V_n : = \bigoplus_{\lambda \mid \fl} (\mathcal{O}_{H_n}/\lambda)^{\times}
\]
where the sum is over all primes of $H_n$ lying above $\fl$. Define the $(S,T_n)$-unit group $\mathcal{O}_{H_n, S, T_n}^{\times}$ by
\[
\mathcal{O}_{H_n, S, T_n}^{\times} := \{u \in \mathcal{O}_{H_n, S_{H_n}}^{\times}: v_{\fp}(u) = 0 \text{ for all finite }\fp \notin S_{H_n}, \text{ and } u\equiv1 \pmod \fq \text{ for all }\fq\in T_n\}.
\]

\begin{lemma}\label{lem:changeT-Gross}
There is an exact sequence of $\Z[G_n]$-modules
\begin{equation}\label{eq:changeT-exact-sequence}
  \mathcal{O}_{H_n,S,T_n}^{\times}\xrightarrow{\ \mathrm{red}_\fl\ } V_n
  \xrightarrow{\ \psi\ }\Cl_S^{T_{n+1}}(H_n)
  \xrightarrow{\ \alpha_n\ }\Cl_S^{T_n}(H_n)\longrightarrow 0,
\end{equation}
where $\mathrm{red}_\fl$ is reduction of $(S,T_n)$-units modulo the primes above $\fl$ and $\alpha_n$ is the natural surjection.
\end{lemma}
\begin{proof}
The map $\mathrm{red}_\fl$ is well defined because $\fl \notin S$ and each $S$-unit is also a $\lambda$-unit. The map $\psi$ is defined as follows: For an element $(u_\lambda)_\lambda \in V_n$, choose $\gamma \in \cO_{H_n}$ such that $\gamma \equiv u_\lambda \pmod \lambda$ for each $\lambda \mid \fl$, and $\gamma \equiv 1 \pmod \fq$ for all $\fq \in T_n$. One can do this because of Chinese Remainder Theorem. Define $\psi((u_\lambda)_\lambda) := [(\gamma)]$. This is well defined because if $\gamma'$ is another such element, then $\frac{\gamma}{\gamma'} \equiv 1 \pmod{T_{n+1}}$ and hence $[(\gamma)] = [(\gamma')]$ in $\Cl_S^{T_{n+1}}(H_n)$. 
    
\underline{Exactness at $\Cl_S^{T_{n+1}}(H_n)$:}  Since $(\gamma) \in P_{H_n}(T_n)$, we have $\alpha_n\psi=0$. Conversely, suppose $[\mathfrak{a}] \in \ker(\alpha_n)$. Then $[\mathfrak{a}]$ is trivial in $\Cl_S^{T_n}(H_n)$. Thus there exists $\beta \in H_n^\times$ and an ideal $\mathfrak{s}$ supported on $S$ such that $\mathfrak{a} = (\beta)\mathfrak{s}$ and $\beta \equiv 1 \pmod{T_n}$. Since $S$ is disjoint from $T_{n+1}$, we have that $(\beta)$ is coprime to $T_{n+1}$. Thus $\psi(\mathrm{red}_\fl(\beta)) = [(\beta)] = \mathfrak{a}$. This proves exactness at $\Cl_S^{T_{n+1}}(H_n)$. 
    
\underline{Exactness at $V_n$:} Suppose $\mathrm{red}_\fl(v) = (u_\lambda)_\lambda$. Since $v \in  \mathcal{O}_{H_n,S,T_n}^{\times}$, we can use $v$ itself as the element $\gamma$ in the construction of $\psi$. Thus $\psi(\mathrm{red}_\fl(v)) = [(v)]$. But $(v)$ is trivial in $\Cl_S^{T_{n+1}}(H_n)$ since $v$ is an $S$-unit. Converesely, suppose $\psi((u_\lambda)_\lambda)=0$. Choose a $\gamma$ as in the construction of $\psi$, so we get that $(\gamma)$ is trivial in $\Cl_{S}^{T_{n+1}}(H_n)$. Thus there exists $\beta \in H_n^\times$ such that $(\gamma) = (\beta)\mathfrak{s}$, where $\mathfrak{s}$ is supported only on $S$ and $\beta \equiv 1 \pmod{T_{n+1}}$. The element $w := \frac{\gamma}{\beta}$ generates the ideal $\mathfrak{s}$, and is an $S$-unit satisfying $w \equiv 1 \pmod{T_n}$. Thus $w \in \mathcal{O}_{H_n,S,T_n}^{\times}$ and $\mathrm{red}_\fl(w) = (u_\lambda)_\lambda$. This proves exactness at $V_n$.
\end{proof}
We show that by passing to the $\chi_0$-component, the module $V_n$ vanishes.
\begin{lemma}
    The $\chi_0$-component of $V_n$ vanishes (i.e. $(V_n)_{\chi_0} =0$.)
\end{lemma}
\begin{proof}
    The prime $\fl$ is unramified in $H_n$ and hence $\text{Frob}_\fl$ is a well defined element of $G_n$. Its action on $\cO_{H_n}/\lambda$ is given by $x \to x^{N\fl}$. Thus, the operator ($\text{Frob}_\fl - N\fl$) acts as $0$ on $V_n$. Passing to the $\chi_0$-component, we get that $e_{\chi_0}(\text{Frob}_\fl-N\fl)$ annihilates $(V_n)_{\chi_0}$. But by the definition of orderly primes, we have $\chi_0(\fl) \neq 1$ and $N\fl \equiv 1 \pmod{p}$. Thus $\chi_0(\fl)-N\fl \not\equiv  0 \pmod{p}$ and hence is a unit in $\Lambda_n := e_{\chi_0}\cO[G_n]$. The module $(V_n)_{\chi_0}$ is thus annihilated by a unit and therefore vanishes. 
\end{proof}

\noindent\textbf{The transition maps:} The transition map from level $n+1$ to level $n$ is the composition of a change of field map and a change of the smoothing set map. We describe these maps below.

\smallskip

\noindent\emph{(a) Change of field.} Let $N:=\Gal(H_{n+1}/H_n)$. By \cite[Lemma~4.6]{DKSW23}, which applies because $S\neq\emptyset$ and $S\cup T_{n+1}$ contains all finite places ramified in $H_{n+1}$, there is a natural isomorphism of $\Z[G_n]$-modules
\[
\nab_S^{T_{n+1}}(H_{n+1})_N\isoto\nab_S^{T_{n+1}}(H_n),
\]
where the subscript $N$ denotes $N$-coinvariants. We let $\mathrm{Nm}_n^{\nabla}\colon\nab_S^{T_{n+1}}(H_{n+1})\to\nab_S^{T_{n+1}}(H_n)$ be the projection onto $N$-coinvariants followed by this isomorphism. It is surjective and $\Z[G_{n+1}]$-linear, and its kernel is $I_N\nab_S^{T_{n+1}}(H_{n+1})$, where $I_N\subseteq\Z[G_{n+1}]$ is the ideal generated by the elements $\tau-1$, with $\tau\in N$.

\smallskip

\noindent\emph{(b) Change of smoothing set.} We refer to the construction of $\nab_S^{T}(H_n)$ in \cite[\S4.4]{DKSW23}. We have $\nab_S^{T}(H_n)=H^1(C^*_{\mathrm{RW}}(T))$ with $C^*_{\mathrm{RW}}(T)=\mathrm{cone}\bigl(C^*_{\mathrm{loc}}(T)\to C^*_{\mathrm{glob}}\bigr)[-1]$, where $C^*_{\mathrm{glob}}$ does not depend on $T$ and $C^*_{\mathrm{loc}}(T)$ is a product of local complexes indexed by the places of $F$. Since $\fl\notin S\cup T_n$ is unramified in $H_n$, the complexes $C^*_{\mathrm{loc}}(T_{n+1})$ and $C^*_{\mathrm{loc}}(T_n)$ have the same factors away from $\fl$, and the inclusions $U_w\subseteq\cO_w^\times$, $w\mid\fl$, give an injective morphism $C^*_{\mathrm{loc}}(T_{n+1})\to C^*_{\mathrm{loc}}(T_n)$ over $C^*_{\mathrm{glob}}$ whose cokernel is $\bigoplus_{\lambda\mid\fl}(\cO_{H_n}/\lambda)^\times=V_n$. Passing to cones gives a short exact sequence
\begin{equation}\label{eq:cone-ses}
0\longrightarrow C^*_{\mathrm{RW}}(T_{n+1})\longrightarrow C^*_{\mathrm{RW}}(T_n)\longrightarrow V_n[0]\longrightarrow0,
\end{equation}
and we let $\beta_n\colon\nab_S^{T_{n+1}}(H_n)\to\nab_S^{T_n}(H_n)$ be the map it induces on $H^1$.

\begin{lemma}\label{lem:beta-construction}
We have the following
\begin{enumerate}[label=\textup{(\roman*)}]
\item There is an exact sequence of $\Z[G_n]$-modules
\[
V_n\longrightarrow\nab_S^{T_{n+1}}(H_n)\xrightarrow{\ \beta_n\ }\nab_S^{T_n}(H_n)\longrightarrow0 .
\]
\item The diagram
\begin{equation}\label{eq:changeT-diagram}
\begin{tikzcd}[column sep=1.6em, row sep=2.4em, ampersand replacement=\&]
0 \arrow[r] \& \Cl_{S}^{T_{n+1}}(H_{n}) \arrow[r] \arrow[d, "\alpha_n"'] \& \nab_{S}^{T_{n+1}}(H_{n}) \arrow[r] \arrow[d, "\beta_n"'] \& X_{S,H_{n}} \arrow[r] \arrow[d, equal] \& 0 \\
0 \arrow[r] \& \Cl_{S}^{T_{n}}(H_{n}) \arrow[r] \& \nab_{S}^{T_{n}}(H_{n}) \arrow[r] \& X_{S,H_{n}} \arrow[r] \& 0
\end{tikzcd}
\end{equation}
commutes, where the rows are the sequences \eqref{eq:RW-def} for $(H_n,S,T_{n+1})$ and $(H_n,S,T_n)$, and $\alpha_n$ is the natural surjection of Lemma \ref{lem:changeT-Gross}.
\end{enumerate}
\end{lemma}
\begin{proof}
(i) follows from the long exact sequence of \eqref{eq:cone-ses}, since $H^0(V_n[0])=V_n$ and $H^1(V_n[0])=0$. For (ii), the rows are exact and they come from the long exact sequence of the exact triangle $C^*_{\mathrm{loc}}\to C^*_{\mathrm{glob}}\to C^*_{\mathrm{RW}}$. In particular, $\Cl_S^{T}(H_n)$ is the cokernel of $H^0(C^*_{\mathrm{loc}}(T))\to H^0(C^*_{\mathrm{glob}})$, and $X_{S,H_n}$ is the kernel of $H^1(C^*_{\mathrm{loc}}(T))\to H^1(C^*_{\mathrm{glob}})$. The first map in \eqref{eq:cone-ses} comes from a morphism of such triangles which is the identity on $C^*_{\mathrm{glob}}$ and on $H^1(C^*_{\mathrm{loc}})$, as the two local complexes only differ in degree $0$. It induces the map $\beta_n$ on the middle terms, identity on $X_{S,H_n}$, and $\alpha_n$ on the class gruops. This gives the commutative diagram stated in the proposition.
\end{proof}

\begin{lemma}\label{lemma:beta_chi-is-iso}
    The map $\beta_n$ induces an isomorphism $\beta_{n,\chi_0}: \nabla_{S}^{T_{n+1}}(H_n)_{\chi_0} \xrightarrow{\sim} \nabla_{S}^{T_n}(H_n)_{\chi_0}$
\end{lemma}
\begin{proof}
Since $(V_n)_{\chi_0} =0$, applying $e_{\chi_0}$ to equation (\ref{eq:changeT-exact-sequence}), we see that $\alpha_n$ induces an isomorphism 
\[
\alpha_{n,\chi_0}: \Cl_S^{T_{n+1}}(H_n)_{\chi_0} \xrightarrow{\sim}\Cl_S^{T_{n}}(H_n)_{\chi_0}.
\]
Applying the five lemma to the $\chi_0$-component of the rows of (\ref{eq:changeT-diagram}), we get that the middle vertical map $\beta_{n,\chi_0}$ is also an isomorphism. 
\end{proof}
We are now ready to prove the compatibility of the $\chi_0$-components of the Ritter--Weiss modules. 
\begin{proposition}\label{prop:RWcompat}
For every $n\geq 1$, there is a natural isomorphism of $\Lambda_n$-modules
\begin{equation}\label{eq:RW-compat-chi}
   \nabla_S^{T_{n+1}}(H_{n+1})_{\chi_0} \otimes_{\Lambda_{n+1}} \Lambda_n
\xrightarrow{\sim}
\nabla_S^{T_n}(H_n)_{\chi_0}. 
\end{equation}
This isomorphism is induced by the composite transition map $t_n:=\beta_{n,\chio}\circ(\mathrm{Nm}_n^{\nabla})_{\chio}\colon\nab_{n+1}\to\nab_n$. In other words, $t_n$ is surjective and $\Lam_{n+1}$-linear, and $\ker(t_n)=I_{n+1,n}\nab_{n+1}$, where $I_{n+1,n}:=\ker(\pi_{n+1,n})$.
\end{proposition}
\begin{proof}
The map $\mathrm{Nm}_n^{\nabla}$ identifies $\nab_S^{T_{n+1}}(H_n)$ with $\nab_S^{T_{n+1}}(H_{n+1})_N=\nab_S^{T_{n+1}}(H_{n+1})\otimes_{\Z[G_{n+1}]}\Z[G_n]$ \cite[Lemma~4.6]{DKSW23}. The functor $M\mapsto M_{\chio}$ is exact and commutes with $N$-coinvariants, and the kernel $I_{n+1,n}$ of $\pi_{n+1,n}$ is $e_{\chio}I_N\cO[G_{n+1}]=I_N\Lam_{n+1}$. Hence $(\mathrm{Nm}_n^{\nabla})_{\chio}\colon\nab_{n+1}\to\nab_S^{T_{n+1}}(H_n)_{\chio}$ is surjective with kernel $I_{n+1,n}\nab_{n+1}$. Therefore it induces an isomorphism $\nab_{n+1}\otimes_{\Lam_{n+1}}\Lam_n\isoto\nab_S^{T_{n+1}}(H_n)_{\chio}$. Composing with the isomorphism $\beta_{n,\chio}$ of Lemma \ref{lemma:beta_chi-is-iso} gives the isomorphism.
\end{proof}

\subsection{Construction of $\nab_\infty$}

Let $\Lam$ be the ring of \S\ref{subsec:char-comp}. We can now define the horizontal Ritter--Weiss module over $\Lambda$ because of the surjective transition maps from Proposition \ref{prop:RWcompat}.

\begin{definition}
    The horizontal Ritter--Weiss module is defined as
    \begin{equation}\label{def:horizontal-RW-module}
        \nab_\infty := \varprojlim_{n} \nab_S^{T_n}(H_n)_{\chi_0} = \varprojlim_n\nab_n.
    \end{equation}
Here the limit is taken along the maps $t_n$ of Proposition \ref{prop:RWcompat}, and $\Lam$ acts on $\nab_\infty$ component-wise, through the projections $\pi_n$.
\end{definition}
Since Fitting ideals are defined only for finitely generated modules, we need the following proposition to make sense of $\Fitt_\Lambda(\nab_\infty)$.

\begin{proposition}\label{prop:HIRW-module-fg}
The module $\nab_\infty$ is finitely generated over $\Lambda$, and we have for all $n\geq 1$,
\[
\nab_\infty \otimes_{\Lambda}\Lambda_n \simeq \nab_S^{T_n}(H_n)_{\chi_0}.
\]
the isomorphism being induced by the projection $\nab_\infty\to\nab_n$. Moreover, $\nab_\infty$ is generated by $d:=\dim_k(\nab_1/\fm_1\nab_1)$ elements.
\end{proposition}
\begin{proof}
Let $k=\cO/\fm_\cO$ be the common residue field of the local rings $\Lam_n$ and $\Lam$, and let $I_{n+1,n}:=\ker(\pi_{n+1,n})$ and $I_n:=\ker(\pi_n)$. Each $\nab_n$ is a finitely generated module over the Noetherian local ring $\Lam_n$. By Proposition \ref{prop:RWcompat}, $\ker(t_n)=I_{n+1,n}\nab_{n+1}\subseteq\fm_{n+1}\nab_{n+1}$, so $t_n$ induces isomorphisms $\nab_{n+1}/\fm_{n+1}\nab_{n+1}\isoto\nab_n/\fm_n\nab_n$. In particular $\dim_k(\nab_n/\fm_n\nab_n)=d$ for all $n$.

\smallskip

By Nakayama's lemma, any $d$ elements of $\nab_n$ whose images span $\nab_n/\fm_n\nab_n$ generate $\nab_n$. Choose such a $d$-tuple $x^{(1)}\in\nab_1^d$, and inductively choose $x^{(n+1)}\in\nab_{n+1}^d$ with $t_n(x^{(n+1)})=x^{(n)}$, which is possible since $t_n$ is surjective. By the above isomorphism, the images of the entries of $x^{(n+1)}$ span $\nab_{n+1}/\fm_{n+1}\nab_{n+1}$, so $x^{(n+1)}$ generates $\nab_{n+1}$. Writing $x^{(n)}=(x^{(n)}_1,\dots,x^{(n)}_d)$, the elements $x_j:=(x^{(n)}_j)_{n\geq1}$, $1\leq j\leq d$, lie in $\nab_\infty$, and we obtain compatible surjections $\varphi_n\colon\Lam_n^d\to\nab_n$, $a\mapsto\sum_ja_jx^{(n)}_j$, and the map $\varphi=\varprojlim_n\varphi_n\colon\Lam^d\to\nab_\infty$, $a\mapsto\sum_ja_jx_j$. 

\smallskip

Let $K_n$ denote the kernel of $\varphi_n$. Since $t_n\circ\varphi_{n+1}=\varphi_n\circ\pi_{n+1,n}$, the map $\pi_{n+1,n}$ sends $K_{n+1}$ into $K_n$. We claim that $K_{n+1}\to K_n$ is surjective. Let $y\in K_n$, and lift it to $a\in\Lam_{n+1}^d$. Then $t_n(\varphi_{n+1}(a))=\varphi_n(y)=0$, so $\varphi_{n+1}(a)\in\ker(t_n)=I_{n+1,n}\nab_{n+1}=\varphi_{n+1}(I_{n+1,n}\Lam_{n+1}^d)$. Choosing $b\in I_{n+1,n}\Lam_{n+1}^d$ with $\varphi_{n+1}(b)=\varphi_{n+1}(a)$, we get $a-b\in K_{n+1}$ and $\pi_{n+1,n}(a-b)=y$. Hence the inverse system $(K_n)_n$ has surjective transition maps, so it satisfies the Mittag-Leffler condition, and Proposition \ref{prop:ML} applied to the exact sequences $0\to K_n\to\Lam_n^d\to\nab_n\to0$ gives an exact sequence
\[
0\longrightarrow K_\infty\longrightarrow\Lam^d\xrightarrow{\ \varphi\ }\nab_\infty\longrightarrow0,
\]
where $K_\infty:=\varprojlim_nK_n$. In particular, $\nab_\infty$ is generated over $\Lam$ by $x_1,\dots,x_d$.

\smallskip

Finally, we show that $\nab_\infty \otimes_{\Lambda}\Lambda_n \simeq \nab_S^{T_n}(H_n)_{\chi_0}$. The projection $\mathrm{pr}_n\colon\nab_\infty\to\nab_n$ is $\Lam$-linear and satisfies $\mathrm{pr}_n\circ\varphi=\varphi_n\circ\pi_n$. Let $y\in\ker(\mathrm{pr}_n)$ and suppose $y=\varphi(a)$ for $a\in\Lam^d$. Then we have $\varphi_n(\pi_n(a))=0$. Since the transition maps of $(K_m)_m$ are surjective, so is the projection $K_\infty\to K_n$, and there is an element $\kappa\in K_\infty$ with $\pi_n(\kappa)=\pi_n(a)$. Then $a-\kappa\in I_n\Lam^d$ and $y=\varphi(a-\kappa)\in I_n\nab_\infty$. Thus we get $\ker(\mathrm{pr}_n)=I_n\nab_\infty$, and $\mathrm{pr}_n$ induces an isomorphism $\nab_\infty\otimes_\Lam\Lam_n=\nab_\infty/I_n\nab_\infty\isoto\nab_n$.
\end{proof}

We now show that the quadratic presentations of the modules $\nab_n$ can be assembled to obtain a quadratic presentation of $\nab_\infty$.

\begin{proposition}\label{prop:quad-pres}
Let $\varphi_n\colon\Lam_n^d\to\nab_n$ and $\varphi=\varprojlim_n\varphi_n\colon\Lam^d\to\nab_\infty$ be the surjections constructed in the proof of Proposition \ref{prop:HIRW-module-fg}. There is a matrix $A\in M_d(\Lam)$ such that the sequences
\[
\Lam^d\xrightarrow{\ A\ }\Lam^d\xrightarrow{\ \varphi\ }\nab_\infty\longrightarrow0\qquad\text{and}\qquad\Lam_n^d\xrightarrow{\ \pi_n(A)\ }\Lam_n^d\xrightarrow{\ \varphi_n\ }\nab_n\longrightarrow0
\]
are exact for all $n\geq 1$. In particular, $\nab_\infty$ admits a quadratic presentation over $\Lam$.
\end{proposition}
\begin{proof}
We keep the notation of the proof of Proposition \ref{prop:HIRW-module-fg}. By Theorem \ref{thm: DKSW main}, passed to $\chio$-components, each $\nab_n$ is quadratically presented over the local ring $\Lam_n$ and $\dim_k(\nab_n/\fm_n\nab_n)=d$. By Lemma \ref{lem:min-quad}, the module of relations $K_n=\ker(\varphi_n)$ is generated by $d$ elements.

We first lift systems of $d$ generators along the tower. Let $P_n\subseteq K_n^d$ be the set of $d$-tuples which generate $K_n$. The $\cO$-module $K_n$ is finitely generated and we equip it with its $p$-adic topology, under which it is compact. By Nakayama's lemma, a $d$-tuple lies in $P_n$ if and only if its image generates the finite $k$-vector space $K_n/\fm_nK_n$. Since $P_n$ is a non-empty union of cosets of the open subgroup $(\fm_nK_n)^d$, it is compact. Since $\pi_{n+1,n}\colon K_{n+1}\to K_n$ is surjective, it maps $P_{n+1}$ onto $P_n$. An inverse limit of non-empty compact Hausdorff spaces is non-empty, so there are $d$-tuples $a^{(n)}\in P_n$ with $\pi_{n+1,n}(a^{(n+1)})=a^{(n)}$ for all $n$. Let $A_n\in M_d(\Lam_n)$ be the matrix with columns $a^{(n)}$. Then $\pi_{n+1,n}(A_{n+1})=A_n$, so that $A:=\varprojlim_nA_n\in M_d(\Lam)$ satisfies $\pi_n(A)=A_n$. The second sequence of the proposition is exact by construction.

It remains to show that the columns of $A$ generate $K_\infty$. Let $\kappa=(\kappa_n)_n\in K_\infty$ be an arbitrary elememt. The sets $B_n:=\{b\in\Lam_n^d:A_nb=\kappa_n\}$ are non-empty, as the columns of $A_n$ generate $K_n$, and closed in $\Lam_n^d$, and hence it is also compact. We also have $\pi_{n+1,n}(B_{n+1})\subseteq B_n$. Therefore there is a compatible family $(b_n)_n$ with $b_n\in B_n$, and $b:=(b_n)_n\in\Lam^d$ satisfies $Ab=\kappa$. This proves that the first sequence is also exact.
\end{proof}
We restate Theorem \ref{thm:HIMC} from \S\ref{subsec:main-results} and end this section with its proof.

\renewcommand{\themainthm}{1}
\begin{mainthm}
The $\Lam$-module $\nab_\infty$ admits a quadratic presentation $\Lam^d\to\Lam^d\to\nab_\infty\to0$ for some $d\geq0$, and we have an equality
\[
\Fitt_\Lam\bigl(\nab_\infty\bigr)=\bigl(\Th_\infty\bigr)
\]
of ideals of $\Lam$. In particular, $\Fitt_\Lam(\nab_\infty)$ is principal and closed.
\end{mainthm}
\begin{proof}
Proposition \ref{prop:quad-pres} proves that $\nab_\infty$ has the above quadratic presentation. Let $A \in M_d(\Lam)$ be as in its proof and let $A_n := \pi_n(A)$. Applying Proposition \ref{prop:quadratic-fitt} to the presentations of Proposition \ref{prop:quad-pres}, we have
\[
\Fitt_\Lam(\nab_\infty)=(\det A)\qquad\text{and}\qquad\Fitt_{\Lam_n}(\nab_n)=(\det A_n)=(\pi_n(\det A)),
\]
while $\Fitt_{\Lam_n}(\nab_n)=(\hat\theta_n)$ by \eqref{eqn:DK-level-n-chio}. In a local ring, two generators of the same principal ideal differ by a unit, and hence the set $W_n:=\{w\in\Lam_n^\times:\det A_n=w\hat\theta_n\}$ is non-empty. It is closed in $\Lam_n$, because $\Lam_n^\times=\Lam_n\smallsetminus\fm_n$ is closed, and hence it is also compact. We also have $\pi_{n+1,n}(W_{n+1})\subseteq W_n$, because $\pi_{n+1,n}(\det A_{n+1})=\det A_n$ and $\pi_{n+1,n}(\hat\theta_{n+1})=\hat\theta_n$. As in the proof of Proposition \ref{prop:quad-pres}, there is a compatible family $(w_n)_n$ with $w_n\in W_n$. It defines a unit $w\in\Lam^\times$, and $\pi_n(\det A)=w_n\hat\theta_n=\pi_n(w\Th_\infty)$ for all $n$, and thus $\det A=w\Th_\infty$. Therefore
\[
\Fitt_\Lam(\nab_\infty)=(\det A)=(\Th_\infty).
\]
Finally, the ideal $(\Th_\infty)=\Th_\infty\Lam$ is closed, because it is the image of the compact space $\Lam$ under the continuous map $x\mapsto\Th_\infty x$.
\end{proof}

\section{A size formula and the arithmetic statistical application}\label{section: size formula and AS applications}
In this section we combine the theorem of Dasgupta--Kakde at the finite layers $H_K$ with the interpolation property of $\Th_\infty$ (Proposition \ref{prop:interpolation of Th}) to obtain a size formula for the class group of $H_K$. We then use Kriz--Nordentoft's density theorem (Theorem \ref{thm: KN-pp}) to prove the arithmetic-statistics consequences: for a positive proportion of cyclic degree-$p$ extensions $K/F$ in our family, the $\chi_0$-component of the class group of $H_K:=HK$ has a fixed, smallest possible size (Theorems \ref{thm:2A} and \ref{thm:2B}). 
We keep the notation of \S\ref{section: Construction of H RW module and Theta}, and let 
\begin{align*}
\cK_p(\cL)&:=\bigl\{K/F:\ K\text{ cyclic of degree }p,\ \ff(K)\text{ a squarefree product of primes in }\cL\bigr\},\\
\cK_p(X,\cL)&:=\bigl\{K\in\cK_p(\cL):\ \N\ff(K)\le X\bigr\}.
\end{align*}
We now impose two further conditions on the sets of places $S$ and $T$, namely
\begin{enumerate}[label=(C\arabic*)]\label{C1-C2}
    \item (Depletion): for every finite place $v \in S$ we have $\chi_0(G_v) \neq 1$, where $G_v \subseteq G$ is the decomposition group at $v$.
    \item (Smoothing): for every $\fq \in T$ we have $\N\fq \not\equiv \chi_0(\fq) \pmod{\fm_\cO}$.
\end{enumerate}

The condition (C1) ensures that the divisor part of the short exact sequence (\ref{eq:RW-def}) vanishes on the $\chi_0$-component, and (C2) ensures that the conclusion of Theorem \ref{thm:2B} holds for the ideal class group instead of the $T$-ray class group. Under (C1)-(C2), the argument of Lemma \ref{lemma: size indep of S and T} shows that $\nab_n \cong \Cl(H_n)_{\chi_0}$, and thus $\nab_\infty \cong \varprojlim_n \Cl(H_n)_{\chi_0}$. Theorem \ref{thm:HIMC} thus becomes a statement about an inverse limit of class groups.   

\subsection{The size formula}

Fix $K\in\cK_p(\cL)$, a degree $p$ cyclic extension of $F$ with conductor a squarefree product of orderly primes. Thus $K\subseteq F_n$ for some $n$, and $K$ is cut out by an order-$p$ character
\[
\eta_K\colon\Del_\infty\longrightarrow \mu_p,
\]
well defined up to the action $\eta_K\mapsto\eta_K^a$ of $(\Z/p)^\times$. The $p-1$ characters $\eta_K,\eta_K^2,\dots,\eta_K^{p-1}$ all cut out the same field $K$. We write $H_K=H\cdot K$, a CM field with $\Gal(H_K/H)\cong\Gal(K/F)\cong\Z/p$.

We first prove a proposition which allows us to pass from smoothed and depleted class groups to ideal class groups.

\begin{lemma}\label{lemma: size indep of S and T}
Assume (C1) and (C2), and let $K$ be a field in $\cK_p(\cL)$. Let $H_K : = H\cdot K$, $G_K:=\mathrm{Gal}(H_K/F)$ and $T_K : = \cup\{\fl_i:\fl_i\mid\ff(K)\}$. We have the following isomorphisms
\[
\Cl_S^{T_K}(H_K)_{\chio}\ \cong\ \Cl^{T_K}(H_K)_{\chio}\ \cong\ \Cl(H_K)_{\chio}.
\]
\end{lemma}
\begin{proof}
The kernel of $\Cl^{T_K}(H_K)\to \Cl_S^{T_K}(H_K)$ is the image of $\bigoplus_v\Z[G_K/D_v]$, the sum running over the finite places $v\in S$, where $D_v\subseteq G_K$ is the decomposition group of $v$. Since $G_K$ is abelian, $D_v$ acts trivially on $\Z[G_K/D_v]$, and its image in $G$ is $G_v$, on which $\chio$ is non-trivial by (C1). Therefore the $\chio$-component of the kernel vanishes and we get the first isomorphism. 
Let $\mathfrak{t}_K$ be the product of the primes of $H_K$ above $T_K$. The exact sequence
\[
\cO_{H_K}^\times\longrightarrow(\cO_{H_K}/\mathfrak{t}_K)^\times\longrightarrow\Cl^{T_K}(H_K)\longrightarrow\Cl(H_K)\longrightarrow0
\]
reduces the second isomorphism to the vanishing of $(W_\fq)_{\chio}$ for every $\fq\in T_K$, where $W_\fq:=\bigoplus_{w\mid\fq}(\cO_{H_K}/w)^\times$. Let $D_\fq\supseteq I_\fq$ be the decomposition and inertia groups of $\fq$ in $G_K$. If $\chio$ is ramified at $\fq$, then $\chio(I_\fq)\neq1$ and $(W_\fq)_{\chio}=0$. Otherwise, let $h\in D_\fq$ be a lift of the Frobenius of $D_\fq/I_\fq$. Then $h$ acts on each $(\cO_{H_K}/w)^\times$ by $x\mapsto x^{\N\fq}$, and thus $e_{\chio}(h-\N\fq)$ annihilates $(W_\fq)_{\chio}$. The ring $\Lam_K:=e_{\chio}\cO[G_K]\cong\cO[\Gal(H_K/H)]$ is local with residue field $k$, and the image of $e_{\chio}(h-\N\fq)$ in $k$ is the reduction of $\chio(\fq)-\N\fq$. This is non-zero by (C2) and the conditions on orderly primes. Hence $e_{\chio}(h-\N\fq)\in\Lam_K^\times$, and $(W_\fq)_{\chio}=0$. This gives us the second isomorphism.
\end{proof}

\begin{proposition}\label{prop:size}
For $K\in\cK_p(\cL)$ cut out by a character $\eta:=\eta_K$, we have
\[
v_p\bigl(\#\Cl(H_K)_{\chio}\bigr)\;=\;f\sum_{j=0}^{p-1}v_p\bigl(\eta^j(\Th_\infty)\bigr)
\;=\;v_p\bigl(\#\Cl(H)_{\chio}\bigr)+f\,(p-1)\,v_p\bigl(\eta(\Th_\infty)\bigr).
\]
\end{proposition}
\begin{proof}
Let $T_K=T\cup\{\fl_i:\fl_i\mid\ff(K)\}$, $G_K=\Gal(H_K/F)$ and $\Lam_K=e_{\chio}\cO[G_K]$. Then $\Lam_K\cong\cO[\Gal(K/F)]\cong\cO[\Z/p]$ is a character group ring. By the theorem of Dasgupta--Kakde (Theorem \ref{thm: DKSW main}) applied to $H_K$ and passed to the $\chio$-component,
the module $\nab_S^{T_K}(H_K)_{\chio}$ has a quadratic presentation over $\Lam_K$, and 
\[
\Fitt_{\Lam_K}\bigl(\nab_S^{T_K}(H_K)_{\chio}\bigr)=(\theta_K),\qquad \theta_K:=\Th_S^{T_K}(H_K)_{\chio}.
\]
Fix a character $\eta^j$ of $\Gal(K/F)$. We have
$$\eta^j(\theta_K)=(\chio\eta^j)\bigl(\Th_S^{T_K}(H_K)\bigr) = L_S^{T_K}\bigl((\chio\eta^j)^{-1},0\bigr).$$
These values are nonzero by (\ref{eqn:order-of-vanishing-of-L_S(chi,s)}) and (C1). Hence $\theta_K$ is a non-zerodivisor of $\Lam_K$, and we can apply Lemma \ref{lemma:DKSW size lemma}. Here $\Psi$ is the set of $\mathrm{Gal}(\overline{\Q}_p/\Q_p)$-conjugates of the characters $\chi_0\eta^j$ of $G_K$. Since $\eta(\theta_K), \eta^2(\theta_K), \dots, \eta^{p-1}(\theta_K)$ are the conjugates of $\eta(\theta_K)$, we have $\prod_{\psi\in\Psi}\psi(\theta_K)=\N_{\cO/\Zp}\bigl(\eta^0(\theta_K)\cdot\N_{\cO[\mu_p]/\cO}(\eta(\theta_K))\bigr)$, and Lemma \ref{lemma:DKSW size lemma} gives
\[
\#\nab_S^{T_K}(H_K)_{\chio}=\#\bigl(\cO/\eta^0(\theta_K)\bigr)\cdot\#\bigl(\cO[\mu_p]/\eta(\theta_K)\bigr).
\]
Since $\cO$ is unramified over $\Zp$ of residue degree $f$, and $\cO[\mu_p]$ is totally ramified of degree $p-1$ over $\cO$, taking $p$-adic valuations gives
\[
v_p\bigl(\#\nab_S^{T_K}(H_K)_{\chio}\bigr)=f\,v_p\bigl(\eta^0(\theta_K)\bigr)+f(p-1)\,v_p\bigl(\eta(\theta_K)\bigr)=f\sum_{j=0}^{p-1}v_p\bigl(\eta^j(\theta_K)\bigr).
\]
We now apply $(-)_{\chio\eta^j}$ to the exact sequence
$0\to\Cl_S^{T_K}(H_K)\to\nab_S^{T_K}(H_K)\to\Div^0_S(H_K)\to0$. The divisor term vanishes on each
$\chio\eta^j$-component by the depletion condition (C1).
Therefore we get $\Cl_S^{T_K}(H_K)_{\chio} \simeq \nab_S^{T_K}(H_K)_{\chio}$ and hence
\[
v_p(\#\Cl_S^{T_K}(H_K)_{\chio})=f\sum_{j=0}^{p-1}v_p\bigl(\eta^j(\theta_K)\bigr).
\]

Choose $n$ such that $K\subseteq F_n$. Then $\eta^j(\Th_\infty)=\eta^j(\hat\theta_n)$, and $\eta^j(\theta_K)$ and $\eta^j(\Th_\infty)$ differ by the normalizing units of \S\ref{section:norm-relations-and-units} and by the Euler factors $1-(\chio\eta^j)^{-1}(\fl_i)\N\fl_i$ for the indices $i\leq n$ with $\fl_i\nmid\ff(K)$. These factors are also units because $\N\fl_i\equiv1\pmod p$ and $(\chio\eta^j)(\fl_i)\equiv\chio(\fl_i)\not\equiv1 \pmod{p}$. Hence $v_p(\eta^j(\theta_K))=v_p(\eta^j(\Th_\infty))$ for $0\leq j\leq p-1$. The depletion and smoothing conditions (C1) and (C2) on $S$ and $T$ ensure that the factors at the places of $S$ and $T$ are $p$-adic units, and this gives 
\[
v_p\bigl(\#\Cl(H_K)_{\chio}\bigr)=f\sum_{j=0}^{p-1}v_p\bigl(\eta^j(\theta_K)\bigr).
\] 
The first equality of the proposition follows from this. For the second equality, the $j=0$ term is
$v_p\bigl(\#(\cO/\Th_\infty(1))\bigr)=v_p(\#\Cl(H)_{\chio})$, which is the case $K=F$. For
$j=1,\dots,p-1$ the characters $\eta,\dots,\eta^{p-1}$ form a single Galois orbit and thus their valuations all have the same value $v_p(\eta(\Theta_\infty))$. The minimum exists by Lemma \ref{lem:KN-applied}, and by Proposition \ref{prop:interpolation of Th} it does not depend on the choice of the Frobenius elements $\sigma_i$.
\end{proof}

\begin{definition}\label{def:m-and-e}
Set
\[
m:=\min_{\eta}v_p\bigl(\eta(\Th_\infty)\bigr),\qquad e:=v_p\bigl(\#\Cl(H)_{\chio}\bigr)+f\,(p-1)\,m,
\]
the minimum taken over order-$p$ characters $\eta$ of $\Del_\infty$. The minimum exists by Lemma~\ref{lem:KN-applied}, and by Proposition \ref{prop:interpolation of Th} it does not depend on the choice of the Frobenius elements $\sigma_i$.
\end{definition}

Therefore for every $K\in \cK_p(\cL)$, we have $v_p(\#\Cl(H_K)_{\chi_0}) \geq e$, where equality holds if and only if $v_p(\eta_K(\Theta_\infty)) =m$. Our arithmetic-statistics results (Theorems \ref{thm:2A} and \ref{thm:2B}) say that equality holds for a positive proportion of fields in $\cK_p(\cL)$, ordered by the norm of the conductor.

\subsection{Application to arithmetic statistics}\label{sec: application to AS}
In this subsection we prove Theorems \ref{thm:2A} and \ref{thm:2B}. We work over an arbitrary totally real field $F$ and keep the notation of the previous sections. Theorem \ref{thm:2A} is the special case $F= \Q$.

Recall that $\cL$ is the set of \emph{all} orderly primes of $F$, and that it has density $\delta>0$ among the primes of $F$. The conditions (O2) and (O3) are Frobenius conditions in the finite abelian extension $M=F(\mu_p)\cdot H_{\chio}$ of $F$. To be more precise, let
\[
\mathcal{C}:=\bigl\{\gamma\in\Gal(M/F):\ \gamma|_{F(\mu_p)}=\mathrm{id},\ \gamma|_{H_{\chio}}\neq\mathrm{id}\bigr\},
\]
and let $\Sigma$ be the finite set of primes of $F$ which fail (O1) of Definition \ref{def:orderly-intro}. For a prime $\fp\notin\Sigma$ we have
\begin{equation}\label{eq:L-Frob}
\fp\in\cL\iff\Frob_\fp\in\mathcal{C}.
\end{equation}
Thus $\cL$ consists of all primes outside the finite set $\Sigma$ whose Frobenius lies in the fixed subset $\mathcal{C}$ of $\Gal(M/F)$, and $\delta=\#\mathcal{C}/[M:F]$. This description of $\cL$ is crucial in \S\ref{sss:selberg-delange}.

The proof of Theorems \ref{thm:2A} and \ref{thm:2B} has two parts. The first part is combinatorial (\S\ref{section:combi-argument}). The density theorem of Kriz--Nordentoft and the pigeonhole principle show that, for a fixed integer $t$ and a fixed ideal $\fm_k$, the proportion in Theorem \ref{thm:2B} is at least $\frac1t\,\#\mathcal{X}_{\mathrm{stable}}(X)/\#\mathcal{X}_{\mathrm{stable}}(\N\fm_k\,X)$, where $\mathcal{X}_{\mathrm{stable}}(X)$ is an explicit set of characters (Proposition \ref{prop:pigeon}). The second part is analytic. We express $\#\mathcal{X}_{\mathrm{stable}}(X)$ as a sum of a multiplicative function over squarefree ideals, and we obtain the asymptotic behavior of this sum from the Selberg--Delange method (\S\ref{sss:selberg-delange}). Since only the above ratio matters, the constants in the asymptotic formula cancel. We start with the combinatorial argument.

\subsubsection{Applying Kriz--Nordentoft's density result}\label{section:combi-argument}

Let $\bar\Del_\infty:=\Del_\infty/\Del_\infty^p$ be the maximal quotient of $\Del_\infty$ of exponent $p$. It is an abelian pro-$p$ group of exponent $p$, and a continuous character of $\Del_\infty$ has order dividing $p$ if and only if it factors through $\bar\Del_\infty$. Thus the order-$p$ characters of $\Del_\infty$ are exactly the non-trivial characters of $\bar\Del_\infty$, and we use the two descriptions interchangeably. Let $\bar\Th_\infty\in\cO[\![\bar\Del_\infty]\!]$ be the image of $\Th_\infty$ under the map $\Lam\cong\cO[\![\Del_\infty]\!]\to\cO[\![\bar\Del_\infty]\!]$ induced by the projection. Then $\eta(\bar\Th_\infty)=\eta(\Th_\infty)$ for every character $\eta$ of $\bar\Del_\infty$.

\begin{lemma}\label{lem:KN-applied}
Assume the condition \textup{(C1)}. Then we have $\bar\Th_\infty\neq0$, and the minimum $m$ of Definition~\ref{def:m-and-e} exists. Also, $m=v_p(\bar\Th_\infty)$ in the sense of Definition~\ref{def:valuation of a measure}. Moreover, there is a finite set $M=\{\eta_1,\dots,\eta_t\}$ of characters of $\bar\Del_\infty$ such that for every character $\eta$ of $\bar\Del_\infty$ there is an index $j$ with $v_p\bigl(\eta\eta_j(\Th_\infty)\bigr)=m$.
\end{lemma}
\begin{proof}
By Proposition \ref{prop:interpolation of Th} we have $\mathbf{1}(\bar\Th_\infty)=L_S^T(\chio^{-1},0)\neq0$, and thus $\bar\Th_\infty\neq0$. By Theorem \ref{thm: KN-pp} and Remark \ref{rem:KN-unramified}, applied to $G=\bar\Del_\infty$ and $\nu=\bar\Th_\infty$, there is a finite set $M=\{\eta_1,\dots,\eta_t\}$ of characters of $\bar\Del_\infty$ such that every character $\eta$ has a translate $\eta\eta_j$ with $v_p(\eta\eta_j(\Th_\infty))=v_p(\bar\Th_\infty)$. Since $\bar\Del_\infty$ is infinite, it has a character $\eta\notin\{\eta_1^{-1},\dots,\eta_t^{-1}\}$, and for such an $\eta$ all translates $\eta\eta_j$ are non-trivial, and thus have order $p$. Therefore the infimum of $v_p(\eta(\Th_\infty))$ over the order-$p$ characters $\eta$ is attained and equals $v_p(\bar\Th_\infty)$.
\end{proof}

Recall that we order the orderly primes of $F$ by the absolute norm. Such an ordering need not be unique, but we fix one such ordering $\cL = \{\fl_1,\fl_2,\fl_3,\dots\}$. Choose an integer $k$ large enough so that every prime dividing any of the conductors $\ff(\eta_1),\ff(\eta_2),\dots,\ff(\eta_t)$ lies in $\{\fl_1,\fl_2,\dots,\fl_k\}$. Such a choice exists because $M$ is a finite set. For a finite set $A \subset \{k+1,k+2,\dots\}$ with $N(\fm_k\prod_{j \in A}\fl_j) \leq X$, where $\fm_k := \fl_1\fl_2\cdots \fl_k$, define 
\[
S_A := \Big\{\text{order-$p$ characters $\eta$ of $\bar{\Delta}_\infty$}: \prod_{j \in A}\fl_j \mid \ff(\eta) \mid \fm_k \prod_{j\in A}\fl_j\Big\}.
\]
We write $S_A(X)$ to mean that the finite set $A$ satisfies $\N(\fm_k\prod_{j \in A}\fl_j) \leq X$. Set $\mathcal X_{\mathrm{stable}}(X):=\bigsqcup_{A}S_A$ where the union is over all such finite sets $A$.
Also define the following sets of characters
\[
  \mathcal X_p(X):=\{\text{order-}p\text{ characters }\eta \mathrm{\ of }\ \bar{\Del}_\infty:\N\ff(\eta)\le X\}, \qquad \mathcal X_{\min}(X):=\{\eta\in\mathcal X_p(X):v_p(\eta(\Th_\infty))=m\}.
\]
Since every field in $\cK_p(X, \cL)$ is cut out by exactly $p-1$ order-$p$ characters, we have 
\[\#\mathcal X_p(X)=(p-1)\#\cK_p(X,\cL),
\] 
and the proportion in Theorem \ref{thm:2A} equals $\#\mathcal{X}_{\min}(X)/\#\mathcal{X}_p(X)$. We start by showing that $\mathcal{X}_{\mathrm{stable}}$ is stable under multiplication by characters in the finite set $M = \{\eta_1, \eta_2, \dots, \eta_t\}$.

\begin{lemma}\label{lem:stable}
If $\eta\in\mathcal X_{\mathrm{stable}}(X)$ then $\eta\eta_i\in\mathcal X_{\mathrm{stable}}(X)$ for every $1\leq i \leq t$.
\end{lemma}
\begin{proof}
Suppose $\eta\in S_A$ for some finite set $A$. Each $\eta_i$ is ramified only at primes of $\{\fl_1,\dots,\fl_k\}$, so multiplying by $\eta_i$ changes only the $\fm_k$-part of the conductor. The part away from $\fm_k$ stays $\prod_{j\in A}\fl_j$ and the $\fm_k$-part still divides $\fm_k$. Hence $\eta\eta_i\in S_A\subseteq\mathcal X_{\mathrm{stable}}(X)$.
\end{proof}

\begin{lemma}\label{lem:sandwich}
For every $X>0$, we have 
\[
\mathcal X_{\mathrm{stable}}(X)\ \subseteq\ \mathcal X_p(X)\ \subseteq\ \mathcal X_{\mathrm{stable}}(\N\fm_k\cdot X).
\]
\end{lemma}
\begin{proof}
Write $\ff(\eta)=\ff_k\,\ff'$ with $\ff_k\mid\fm_k$ and $\ff'$ coprime to $\fm_k$. If $\eta\in S_A(X)$ then $\N(\fm_k\ff')\le X$, and $\ff(\eta)\mid\fm_k\ff'$ gives $\N\ff(\eta)\le X$, and therefore $\eta\in\mathcal X_p(X)$. This proves the first inclusion. For the second inclusion, if $\eta\in\mathcal X_p(X)$ then $\N\ff'\le\N\ff(\eta)\le X$, so we get $\N(\fm_k\ff')=\N\fm_k\cdot\N\ff'\le\N\fm_k\cdot X$. Thus $\eta\in S_A(\N\fm_k X)$ where $A$ is the finite set of indices $\{j>k\}$ such that $\fl_j \mid \ff'$.
\end{proof}

By Lemma \ref{lem:KN-applied}, for each $\eta\in\mathcal X_{\mathrm{stable}}(X)$ we may choose $j(\eta)$ with $v_p(\eta\eta_{j(\eta)}(\Th_\infty))=m$. Since the map $\eta\mapsto\eta\eta_{j(\eta)}$ is at most $t$-to-one, we get $\#\mathcal{X}_{\mathrm{min}}(X) \geq \frac{1}{t} \#\mathcal{X}_{\mathrm{stable}}(X)$. Together with Lemma \ref{lem:sandwich}, this gives the following proposition. 

\begin{proposition}\label{prop:pigeon}
For every $X$,
\[
\frac{\#\mathcal X_{\min}(X)}{\#\mathcal X_p(X)}\ \ge\ \frac1t\cdot\frac{\#\mathcal X_{\mathrm{stable}}(X)}{\#\mathcal X_{\mathrm{stable}}(\N\fm_k\, X)} .
\]
\end{proposition}
Everything is now reduced to the asymptotics of $\#\mathcal X_{\mathrm{stable}}(X)$, which we treat in the next two subsections.

\subsubsection{The size of $S_A$}\label{sec:size of S_A}
We now compute $\#S_A$, and hence $\mathcal{X}_{\mathrm{stable}}(X)$. For a squarefree product $\ff$ of orderly primes, let $\Cl_\ff(F)$ be the $p$-part of the ray class group of $F$ of conductor $\ff$. Thus if $\ff =  \fl_1\fl_2\cdots\fl_n$, then $\Cl_\ff(F) = \Gal(H_n/H) = \Delta_n$. In general, $\Cl_\ff(F)$ is a finite abelian $p$-group, and the order-$p$ characters of $\Del_\infty$ unramified outside $\ff$ are precisely the non-trivial homomorphisms $\Cl_\ff(F)\to\mu_p$. Denote their number by
\[
N_F(\ff):=\#\text{Hom}(\Cl_\ff(F),\Z/p)=p^{\mu(\ff)},\qquad \mu(\ff):=\dim_{\F_p}\Cl_\ff(F)/p\Cl_\ff(F) ,
\]
where $\mu(\ff)$ is the minimal number of generators of $\Cl_\ff(F)$. For comparison, when $F=\Q$ we have $N_{\Q}(\ff) = p^{\omega(\ff)}$. We have the following exact sequence from class field theory
\begin{equation}\label{eq:defect-SES}
\cO_F^\times\ \xrightarrow{\ \lambda_\ff\ }\ \bigoplus_{\fl\mid\ff}V_\fl\ \xrightarrow{\ \iota_\ff\ }\ \Cl_\ff(F)\ \longrightarrow\ \Cl(F)_{(p)}\ \longrightarrow\ 0,
\end{equation}
where $V_\fl:=\bigl((\cO_F/\fl)^\times\bigr)_{(p)}$ is the $p$-part of the residue field's unit group. By Dirichlet's unit theorem $\cO_F^\times$ has free $\Z$-rank $r:=[F:\Q]-1$ (as $F$ is totally real), so the image of $\lambda_\ff$ is generated by at most $r$ elements. Denote the $p$-rank of $\Cl(F)_{(p)}$ by $\rho:=\rk_p\Cl(F)$. For a finite abelian $p$-group $G$, denote the minimal number of generators by $\mu(G)=\dim_{\F_p}G/pG$. We use the following well-known fact about $\mu(G)$:

\smallskip

\noindent \textbf{Fact:} If $0\to H\to G\to Q\to0$ is a short exact sequence of finite abelian $p$-groups, then 
\begin{equation}\label{fact:min gen in SES}
\mu(Q)\ \le\ \mu(G)\ \le\ \mu(Q)+\mu(H).
\end{equation}

The following lemma uses this fact to compare $\mu(\ff) := \mu(\Cl_\ff(F))$ and $\omega(\ff)$.
\begin{lemma}\label{lem:gen-bounds}
Let $r=[F:\Q]-1$ and $\rho=\rk_p\Cl(F)$. For every squarefree product $\ff$ of orderly primes, we have
\[
\omega(\ff)-r\ \le\ \mu(\ff)\ \le\ \omega(\ff)+\rho .
\]
\end{lemma}
\begin{proof}
The sum $\bigoplus_{\fl\mid\ff}V_\fl$ of cyclic groups has  $\mu=\omega(\ff)$, and since $r$ is the unit rank of $F$, we have $\mu(\mathrm{im}(\lambda_f)) \leq \omega(\ff)$ by (\ref{eq:defect-SES}). Applying (\ref{fact:min gen in SES}) to the short exact sequence $\;0\to\mathrm{im}(\lambda_\ff)\to\bigoplus_{\fl\mid\ff}V_\fl\to \mathrm{im}(\iota_\ff)\to0\;$, we get 
\[
\omega(\ff)-r\ \le\ \mu(\mathrm{im}(\lambda_\ff))\ \le\ \omega(\ff).
\]
Since $\mathrm{im}(\lambda_\ff))$ is a subgroup of $\Cl_\ff(F)$, this proves the left inequality of the lemma. For the other inequality, we apply the above fact to 
\[
\;0\to\mathrm{im}(\iota_\ff)\to \Cl_\ff(F)\to\Cl(F)_{(p)}\to0\;
\]
and obtain 
\[
\mu(\ff) \leq \ \mu(\mathrm{im}(\iota_\ff))+ \mu(\Cl(F)_{(p)}) \ \leq \ \omega(\ff)+\rho.
\]
\end{proof}

The above lemma thus shows that the quantities $\mu(\ff)$ and $\omega(\ff)$ can differ at most by comstants $r$ and $\rho$ coming from $F$. The lemma that follows is the key result of this section, and it shows that $\mu(\ff)$ and $\omega(\ff)$ behave the same way beyond a finite defect $B$.

\begin{lemma}\label{lem:stabilization}
There is a finite set $B$ of orderly primes such that, for every squarefree product $\ff$ of orderly primes with $B\subset\text{supp}(\ff)$ and every orderly prime $\fl'\nmid\ff$, we have
\[
\mu(\ff\fl')=\mu(\ff)+1. 
\]
Consequently, we have $N_F(\ff\fl')=p\cdot N_F(\ff).$
\end{lemma}
\begin{proof}
Let $\ff$ be a squarefree product of orderly primes, and $\fl'$ be an orderly prime coprime to $\ff$. Since $\mu(\bigoplus_{\fl\mid\ff\fl'}V_\fl) = \mu(\bigoplus_{\fl\mid\ff}V_\fl)+1$, we have 
\[
\mu(\ff) \ \leq \ \mu(\ff\fl') \ \leq \ \mu(\ff)+1.
\]
In other words, the minimal number of generators of $\Cl_{\ff\fl'}(F)$ can grow by at most $1$. Define the defect 
\[
D(\ff):= \mu(\ff)-\omega(\ff)+r
\]
By Lemma \ref{lem:gen-bounds}, we have 
\[
0 \ \leq \ D(\ff) \ \leq \ \rho+r.
\]
Since $D(\ff\fl') \leq D(\ff)$, we get that the function $D$ is integer-valued, bounded, and non-increasing in $\omega(\ff)$. Thus $D(\ff)$ stabilizes to its minimum. In other words, there exists a finite set $B$ of orderly primes, such that for any $\ff$ with $B \subset \text{supp}(\ff)$ and any $\fl' \nmid \ff$, we have $D(\ff\fl') = D(\ff)$. Equivalently, $\mu(\ff\fl') = \mu(\ff)+1$. 
\end{proof}

We now fix a finite set $B$ as in the above lemma, and enlarge $k$ so that $\{\fl_1,\fl_2,\dots,\fl_k\}$ contains $B$ as well as all the prime factors of $\ff(\eta_1),\ff(\eta_2),\dots,\ff(\eta_t)$, where $M = \{\eta_1, \eta_2, \dots, \eta_t \}$ is as in \S\ref{section:combi-argument}. We use the same notation as before: for a finite set $A \subset \{k+1, k+2, \dots\}$, let 
\[\ff_A : = \prod\limits_{j \in A} \fl_j, \qquad \fm_k := \prod\limits_{i=1}^{k} \fl_i,
\]
Recall that we have
\[
S_A = \Big\{\text{order-$p$ characters $\eta$ of $\bar{\Delta}_\infty$}: \ff_A \mid \ff(\eta) \mid \fm_k \ff_A\Big\}.
\]
Let $\ff$ be a squarefree product of orderly primes. For an orderly prime $\fl'\nmid\ff$, allowing extra ramification at $\fl'$ enlarges the ray class field, giving a surjection
\begin{equation}\label{eq:relaxCFT}
\Cl_{\ff \fl'}(F)\ \twoheadrightarrow\ \Cl_{\ff}(F),
\end{equation}
whose kernel is the image of the inertia $V_{\fl'}$ at the new prime, and is therefore cyclic. Using this fact from class field theory, we prove the following lemma about the structure of the kernel of $\Cl_{\ff\ff_A}(F)/p \twoheadrightarrow \Cl_\ff(F)/p$ as an $\F_p$-vector space. 

\begin{lemma}\label{lemma: CFT lemma}
Let $A \subset \{k+1,k+2,\dots\}$ be a finite set and let $\overline\sigma_{\fl_j}\in\Cl_{\fm_k\ff_A}(F)/p$ denote the class of a generator of the inertia subgroup $\iota_{\fm_k\ff_A}(V_{\fl_j})$ for each $j \in A$. Then the reduction map $\pi:\Cl_{\fm_k\ff_A}(F)/p\to\Cl_{\fm_k}(F)/p$ is surjective, its kernel is spanned by $\{\overline\sigma_{\fl_j}:j \in A\}$, and these $\omega(\ff_A) = |A|$ classes form an $\F_p$-basis of $\ker\pi$. In particular, they are linearly independent in $\Cl_{\fm_k\ff_A}(F)/p$, and there is a short exact sequence of $\F_p$-vector spaces
\begin{equation}\label{eq:count-SES}
0\ \longrightarrow\ \bigoplus_{j \in A}\F_p\,\overline\sigma_{\fl_j}\ \longrightarrow\ \Cl_{\fm_k\ff_A}(F)/p\ \xrightarrow{\ \pi\ }\ \Cl_{\fm_k}(F)/p\ \longrightarrow\ 0 .
\end{equation}
\end{lemma}
\begin{proof}
Repeatedly applying the surjection  (\ref{eq:relaxCFT}) one prime at a time gives 
\begin{equation}\label{eq:CFT-integral-SES}
0\ \longrightarrow\ N\ \longrightarrow\ \Cl_{\fm_k\ff_A}(F)\ \xrightarrow{\ \pi\ }\ \Cl_{\fm_k}(F)\ \longrightarrow\ 0 .
\end{equation}
where the kernel $N$ is generated by inertia at the primes in $A$. This is a short exact sequence of finite abelian $p$-groups, and it need not split. Since $\otimes_\Z~\Z/p$ is right exact, applying it to the above sequence gives
\begin{equation}
N/pN \longrightarrow\ \Cl_{\fm_k\ff_A}(F)/p\ \xrightarrow{\ \pi\ }\ \Cl_{\fm_k}(F)/p\ \longrightarrow\ 0 .
\end{equation}
Since $N$ is generated by the cyclic inertia subgroups $\iota_{\fm_k\ff_A}(V_\fl)$ for $\fl \in A$, the kernel of $\pi$, which is the image of $N/pN$, is spanned by the classes $\overline{\sigma}_{\fl}$, with $\fl \in A$. We show that these classes are also linearly independent over $\F_p$ by a dimension count. 
\begin{equation*}
    \mathrm{dim}_{\F_p} (\mathrm{ker}(\pi)) \ = \ \mathrm{dim}_{\F_p}(\Cl_{\fm_k\ff_A}(F)/p) - \mathrm{dim}_{\F_p}(\Cl_{\fm_k}(F)/p) \ =\  \mu(\fm_k\ff_A)-\mu(\fm_k)
\end{equation*}
By Lemma \ref{lem:stabilization} we have $\mu(\fm_k\ff_A)-\mu(\fm_k) = \omega(\ff_A) = |A|$. Therefore, the set of classes $\{\overline{\sigma}_\fl : \fl \in A\}$ is an $\F_p$-basis of $\ker(\pi)$, which gives the short exact sequence of $\F_p$-vector spaces in (\ref{eq:count-SES}).
\end{proof}

For the $A$ as in the above lemma, we can extend the $\F_p$-basis of $\ker \pi$ to a basis of $\Cl_{\fm_k\ff_A}(F)/p$ by adding $\mu(\fm_k\ff_A) - \mu(\fm_k) = |A|$ many vectors. A character $\eta: \Cl_{\fm_k\ff_A}/p \to \mu_p$ is characterized by its values on such a basis of $\Cl_{\fm_k\ff_A}(F)/p$, and $\eta$ is ramified at $\ff_A$ if and only if $\eta(\overline\sigma_{\fl_j}) \neq 0$ for all $j \in A$. We therefore get the following count
\[
\#S_A(X) = p^{\mu(\fm_k)} \ (p-1)^{|A|}.
\]
We have
\[
\#\mathcal{X}_{\mathrm{stable}}(X)=p^{\mu(\fm_k)}\sum_{\substack{(\ff',\fm_k)=1\\ \N\ff'\le X/\N\fm_k}}\!\!(p-1)^{\omega(\ff')}=p^{\mu(\fm_k)}P\!\left(\tfrac{X}{\N\fm_k}\right).
\]
where 
\[
P(Y) \ : = \ \sum\limits_{\substack{(\ff, \fm_k)=1 \\ N\ff \leq Y}}(p-1)^{\omega(\ff)}
\]
where the sums are over squarefree products $\ff$ of primes in $\cL$. It remains to determine the asymptotic behavior of $P(Y)$, which we do in the next subsection using the Selberg--Delange method [See \cite{pierce2025guidetauberiantheoremsarithmetic} and \cite{MR3363366}]. 

\subsubsection{Counting via the Selberg--Delange method}\label{sss:selberg-delange}
For an ideal $\ff$ of $F$, define 
\[
a(\ff) : = (p-1)^{\omega(\ff)} \cdot \mathbbm{1}[\ff \text{ is a squarefree product of primes in } \cL], 
\]
where $\omega(\ff)$ is the number of prime factors of $\ff$. 
Consider the Dirichlet series
\[
\mathcal{F}_k(s)\ =\ \sum\limits_{\substack{(\ff, \fm_k)=1}}\frac{a(\ff)}{\N\ff^{\,s}} \ = \ \sum\limits_{n \geq 1}\frac{b_k(n)}{n^s}.
\]
where $b_k(n) = \sum_{\N\ff =n, \ (\ff,\fm_k)=1}a(\ff)$. Thus we have
\[
\#\mathcal{X}_{\mathrm{stable}}(X) \ = \ p^{\mu(\fm_k)}\sum\limits_{n \leq X/N\fm_k}b_k(n).
\]
We recall the Selberg--Delange method below and apply it to $\mathcal{F}_k(s)$. Let $\alpha := p-1$, and
\[
\mathcal{U}(c_0) = \left\{s = \sigma+i\tau: \sigma \geq 1 - \frac{c_0}{(1+ \log^+|\tau|)}\right\},
\]
where $\log^+|\tau| : = \max\{1, \log|\tau|\}$ and $c_0 >0$ is a constant.

\begin{theorem}[Selberg--Delange]\label{thm:Selberg--Delange}
Let $\mathcal{G}(s) = \sum\limits_{n\geq 1} \frac{c_n}{n^s}$ be a Dirichlet series, converging for $\sigma > 1$, where the coefficients $c_n$ are non-negative integers. Let $z>0$ and assume there exist constants $c_0>0$ and $M_0>0$ such that the function $\mathcal{G}(s)\zeta(s)^{-z}$, defined for $\sigma>1$, extends to a holomorphic function $G(s)$ on an open set containing $\mathcal{U}(c_0)$. Further, assume that 
\[
|G(s)| \leq M_0(1+|\tau|)^{1/2} \quad \quad \mathrm{for } \ s \in \mathcal{U}(c_0). 
\]
Then, as $x \to \infty$,
\[
\sum\limits_{n\leq x}c_n = x(\log x)^{z-1}\left(\frac{G(1)}{\Gamma(z)} + O\left(\frac{1}{\log x}\right)\right).
\]
\end{theorem}
This is the $N=0$ case of \cite[Ch.~II.5, Thm.~5.2]{MR3363366}. We verify the hypotheses of the above theorem for $\mathcal{G}(s) = \mathcal{F}_k(s)$ and $z=\alpha\delta$. We need to show that for some $c_0>0$, the function 
\[
G_k(s) : = \mathcal{F}_k(s) \zeta(s)^{-z} \quad \mathrm{for} \ \sigma>1
\]
extends holomorphically to an open set containing $\mathcal{U}(c_0)$. We shall also show that $G_k(1)>0$, so that the main term in Theorem \ref{thm:Selberg--Delange} does not vanish. Let
\[
\zeta_{\cL}(s) \ := \ \prod\limits_{\fl \in \cL} (1-N\fl^{-s})^{-1} \quad \mathrm{for} \ \sigma>1.
\]
Since $a(\fl) = \alpha$ for $\fl \in \cL$, we expect $\mathcal{F}_k(s)$ to behave like $\zeta_{\cL}(s)^\alpha$. Since $\cL$ has density $\delta >0$, we expect $\zeta_{\cL}(s)$ to behave like $\zeta(s)^\delta$. Accordingly we write for $\sigma>1$,
\[
G_k(s)=\mathcal H_k(s)\cdot\Phi(s)^{\alpha},\qquad\text{where}\quad \mathcal H_k(s):=\frac{\mathcal F_k(s)}{\zeta_\cL(s)^{\alpha}}\quad\text{and}\quad \Phi(s):=\frac{\zeta_\cL(s)}{\zeta(s)^{\delta}}.
\]
This holds because $\zeta(s)^{z}=\bigl(\zeta(s)^{\delta}\bigr)^{\alpha}$, as $\alpha$ is an integer. We treat the two factors separately.

\begin{proposition}\label{prop:H}
The function $\mathcal H_k(s)$ extends to a holomorphic function for $\sigma>\frac12$, which is bounded for $\sigma\ge\frac34$ and satisfies $\mathcal H_k(1)>0$.
\end{proposition}
\begin{proof}
Since $\alpha$ is a positive integer, $\zeta_\cL(s)^{\alpha}=\prod_{\fl\in\cL}(1-\N\fl^{-s})^{-\alpha}$ for $\sigma>1$. This gives
\[
\mathcal H_k(s)=\prod_{\substack{\fl\in\cL\\ \fl\nmid\fm_k}}Q\bigl(\N\fl^{-s}\bigr)\cdot\prod_{\fl\mid\fm_k}\bigl(1-\N\fl^{-s}\bigr)^{\alpha} \qquad \mathrm{for }\ \sigma>1, \qquad \text{where} \quad Q(x):=(1+\alpha x)(1-x)^{\alpha}.
\]
The polynomial $Q$ satisfies $Q(0)=1$ and $Q'(0)=\alpha-\alpha=0$, and therefore $Q(x)=1+x^2R(x)$ for a polynomial $R$. Hence $|Q(x)-1|\le K|x|^2$ for $|x|\le1$, for some constant $K$ depending only on $p$. For $\epsilon>0$ and  $\sigma\ge\frac{1}{2}+\epsilon$, we get $|Q(\N\fl^{-s})-1|\le K\N\fl^{-1-2\epsilon}$, and $\sum_{\fl}K\N\fl^{-1-2\epsilon}<\infty$. Hence the first product is holomorphic for $\sigma>\frac{1}{2}+\epsilon$, for every $\epsilon>0$, and it is bounded by $\exp\bigl(K\sum_\fl\N\fl^{-3/2}\bigr)$ for $\sigma\ge\frac{3}{4}$. Finally, at $s=1$ all factors are positive real numbers and $\sum_\fl|Q(\N\fl^{-1})-1|<\infty$, and thus the product converges to a positive number. Hence $\mathcal H_k(1)>0$.
\end{proof}

\begin{proposition}\label{prop:Phi}
There exists a constant $c_0 \in (0,\frac14]$ such that the function $\Phi(s)$ extends to a holomorphic function on an open set $\mathcal{U}'$ containing $\mathcal{U}(c_0)$, and it satisfies $|\Phi(s)| \ll (1+|\tau|)^{1/2\alpha}$ for $s \in \mathcal{U}(c_0)$, and $\Phi(1)>0$.
\end{proposition}
\begin{proof}
For a character $\psi$ of $\mathrm{Gal}(M/F)$, let $L(s,\psi)$ be the associated Hecke $L$-function. The trivial character $\psi_0$ corresponds to $L(s, \psi_0) = \zeta_F(s)$. For $\sigma>1$, we have $L(s,\psi) = \prod_{\fp}(1-\psi(\fp)\N\fp^{-s})^{-1}$ where $|\psi(\fp)| \leq 1$ and $\psi(\fp) = \psi(\Frob_{\fp})$ for $\fp \notin \Sigma$. We write the indicator function of $\cL$ as a linear combination of the functions $\fp \to \psi(\Frob_{\fp})$. For $\fp \notin \Sigma$,
\[
\mathbbm{1}_{\cL}(\fp) = \mathbbm{1}_{\mathcal{C}}(\Frob_{\fp}) = \sum\limits_{\psi} c_\psi \psi(\Frob_{\fp}), 
\]
where $c_\psi = \frac{1}{[M:F]}\sum\limits_{\gamma \in \mathrm{Gal}(M/F)}\overline{\psi(\gamma)}$. Therefore, $c_{\psi_0} = \frac{\#\mathcal{C}}{[M:F]} = \delta$. Moreover, each $c_{\psi}$ is a real number since $\overline{\psi(\gamma)} = \psi(\gamma^{-1})$ and $\mathcal{C}^{-1} = \mathcal{C}$. 

We now write $\Phi(s)$ as a product of $L$-functions. For $\sigma > 1$, we expand the logarithms of the Euler products of $\zeta_{\cL}(s)$ and of $L(s,\psi)$ using $-\log(1-x) = \sum_{h\geq 1} x^h/h$.  Therefore we get,
\[
\log \zeta_{\cL}(s) \ = \ \sum\limits_{\psi} c_{\psi}\log L(s,\psi) \ + \ E(s) 
\]
where $E(s)$ consists of the terms with $h\geq 2$, and the finitely many primes in $\Sigma$. Since $\sum_{\fp}\N\fp^{-2\sigma}$ converges uniformly for $\sigma > 1/2$, the function $E(s)$ is holomorphic for $\sigma > 1/2$, and bounded for $\sigma \geq 3/4$. Exponentialting and dividing by $\zeta(s)^{\delta}$, we get for $\sigma > 1$,
\begin{equation}\label{eqn:factorization of Phi}
    \Phi(s) \ = \ \Big(\frac{\zeta_F(s)}{\zeta(s)}\Big)^\delta \cdot \prod\limits_{\psi \neq \psi_0} L(s,\psi)^{c_\psi}\cdot e^{E(s)}.
\end{equation}

Let $L(s)$ be one of the finitely many functions $\zeta(s),\ \zeta_F(s), \ $ and $L(s,\psi)$ for $\psi \neq \psi_0$, and let $n: = [F:\Q]$. The function $L(s)$ extends meromorphically to $\mathbb{C}$. It is entire, except for $\zeta$ and $\zeta_F$ which only have a simple pole at $s=1$. We use the following standard facts about $L(s)$.
    \begin{enumerate}[label=(\roman*)]
        \item (Non-vanishing) $L(s)$ has no zeros on the line $\sigma = 1$. Moreover, there is a constant $c_L \in (0,1]$ such that $L(s) \neq 0$ and $1/|L(s)| \ll \log(|\tau|+3)$ for $|\tau| \geq 1$ and $\sigma \geq 1- c_L/\log(|\tau|+3)$. This can be found in \cite{MR3363366} for $\zeta(s)$, and in \cite{landau1918ideale} for Hecke $L$-functions. 
        \item (Growth bound) For $0< \eta \leq 1/2, \ -\eta \leq \sigma \leq 1+\eta$, and $|\tau| \geq 1$, we have
        \[
        |L(s)| \ll (|\tau|+3)^{n(1+\eta-\sigma)/2},
        \]
        where the implied constant depends only on $\eta, F$, and $M$. This is the convexity bound given by the Phragmén--Lindelöf principle, in the explicit form of Rademacher \cite{rademacher1959phragmen}.
    \end{enumerate}
Let $c:= \min_Lc_L$ over all the finitely many functions $L(s)$. Choose $c_1 \in (0,1/2]$ such that none of the functions $L(s)$ vanishes for $\sigma>1-c_1$ and $|\tau| \leq 1$. Let $\kappa : = \delta + \sum_{\psi \neq \psi_0}|c_\psi|$ and 
\[
c_0 : = \min\{\frac14,\frac c4, \frac{c_1}{4}, \frac{1}{4n\alpha\kappa }\}, \ \ \mathcal{U}' := \bigg\{s: \sigma >1-\frac{2c_0}{1+\log^+|\tau|}\bigg\}. 
\]
Then $\mathcal{U}'$ is open and $\mathcal{U}(c_0) \subset \mathcal{U}' \subset \{\sigma>1/2\}$. Since $\log(|\tau|+3) \leq 2(1+\log|\tau|$ for $|\tau|\geq 1$, every $s \in \mathcal{U}'$ with $|\tau| \geq 1$ satisfies $\sigma > 1-c/\log(|\tau|+3)$. Thus by (i) and the choice of $c_1$, the functions $\zeta, \ \zeta_F$, and $L(s,\psi)$ with $\psi \neq \psi_0$ have no zeros in $\mathcal{U}'$. The quotient $\zeta_F(s)/\zeta(s)$ is holomorphic on $\mathcal{U}'$, since the simple poles at $s=1$ cancel each other. It also has no zeros in $\mathcal{U}'$ since its value at $s=1$ is the residue of $\zeta_F(s)$ at $s=1$. Hence $\zeta_F(s)/\zeta(s)$ and the $L(s,\psi)$ with $\psi \neq \psi_0$ have holomorphic logarithms on $\mathcal{U}'$ and extend those for $\sigma > 1$. Therefore equation (\ref{eqn:factorization of Phi}) extends $\Phi(s)$ holomorphically to $\mathcal{U}'$.

Now let  $s \in \mathcal{U}(c_0)$ with $|\tau|\geq 1$. Then $\sigma > 1 -c_0$ and fact (i) holds at $s$. We apply fact (ii) with $\eta = c_0$. If $1-c_0\leq \sigma \leq 1+c_0$, then $1+\eta-\sigma \leq 2c_0$ and (ii) gives $|L(s)| \ll (|\tau|+3)^{nc_0}$. If $\sigma > 1 + c_0$, the Euler product gives $|L(s)| \leq \zeta_F(1+c_0)$ or $|L(s)| \leq \zeta(1+c_0)$. Hence 
\[
|L(s)| \ll (|\tau|+3)^{nc_0} \qquad \mathrm{and} \qquad   1/|L(s)| \ll \log(|\tau|+3).
\]
Since the exponents in equation (\ref{eqn:factorization of Phi}) are real, we have $|L(s,\psi)^{c_\psi}| = |L(s,\psi)|^{c_\psi}$, and similarly $|(\zeta_F(s)/\zeta(s))^\delta| = |\zeta_F(s)|^\delta|\zeta(s)|^{-\delta}.$ We use the upper bound for the factors with a positive exponent, and the lower bound for those with a negative exponent, and $|e^{E(s)}| \ll 1$. The positive exponents in equation (\ref{eqn:factorization of Phi}) add up to atmost $\kappa$, and since $nc_0\kappa \leq 1/4\alpha$, we get 
\[
|\Phi(s)| \ll (|\tau|+3)^{nc_0\kappa} (\log(|\tau|+3))^{\kappa} \ll (|\tau|+3)^{1/4\alpha} (\log(|\tau|+3))^\kappa \ll (1+|\tau|)^{1/2\alpha}.
\]
For $s \in \mathcal{U}(c_0)$ with $|\tau| \leq 1$, the function $\Phi(s)$ is bounded. And finally, $\Phi(s) > 0$ for real $s>1$, and thus equation (\ref{eqn:factorization of Phi}) gives $\Phi(1)>0$. 
\end{proof}

\noindent\textbf{Proof of Theorem \ref{thm:2B}.}
Applying the Selberg--Delange method with $G(s) = \mathcal{F}_k(s)$, we get 
\[
P(Y) = \sum\limits_{n \leq Y} b_k(n) \ \sim \ Y(\log Y)^{\alpha\delta-1}\left(\frac{G_k(1)}{\Gamma(\alpha\delta)}\right) \qquad \mathrm{as} \ Y \to \infty.
\]
Therefore
\[
\frac{\#\mathcal X_{\mathrm{stable}}(X)}{\#\mathcal X_{\mathrm{stable}}(\N\fm_k X)}=\frac{p^{\mu(\fm_k)}P(X/\N\fm_k)}{p^{\mu(\fm_k)}P(X)}\ \xrightarrow{\ X\to\infty\ }\ \frac{1}{\N\fm_k}>0 ,
\]
Combining this with Proposition \ref{prop:pigeon}, we get 
\[
\liminf_{X\to\infty}\frac{\#\{K\in\cK_p(X,\cL):v_p(\#\Cl(H_K)_{\chio})=e\}}{\#\cK_p(X,\cL)}\ =\ \liminf_{X\to\infty}\frac{\#\mathcal X_{\min}(X)}{\#\mathcal X_p(X)}\ \ge\ \frac{1}{t\N\fm_k}\ >\ 0 ,
\]
which proves Theorem~\ref{thm:2B}.

\phantomsection
\addcontentsline{toc}{section}{References}

\bibliographystyle{alpha}
\bibliography{mybib}
\end{document}